\documentclass[11pt]{article}
\usepackage[dvips]{epsfig}
\usepackage{amsmath}
\usepackage{amsfonts}
\usepackage{amssymb}
\usepackage{graphicx}
\usepackage{latexsym,amssymb,amsmath,amsthm,amsfonts}
\usepackage{psfrag}
\usepackage{bbm}
\usepackage{float}
\usepackage{latexsym}
\usepackage{enumerate}
\usepackage{color}
\usepackage{xcolor}
\usepackage{mathrsfs}
\usepackage{enumitem}
\usepackage{hyperref}
\usepackage[margin=1.15in]{geometry}

\theoremstyle{plain}
\newtheorem{lem}{Lemma}[section]
\newtheorem{thm}{Theorem}[section]
\newtheorem{cor}{Corollary}[section]
\newtheorem{prop}{Proposition}[section]
\newtheorem{rem}{Remark}[section]

\numberwithin{equation}{section}

\newcommand{\be}{\begin{equation}}
\newcommand{\ee}{\end{equation}}
\newcommand{\bi}{\bibitem}
\newcommand{\ben}{\begin{enumerate}}
\newcommand{\een}{\end{enumerate}}
\newcommand{\beq}{\begin{eqnarray}}
\newcommand{\eeq}{\end{eqnarray}}
\newcommand{\beqn}{\begin{eqnarray*}}
\newcommand{\eeqn}{\end{eqnarray*}}

\newcommand{\divm}{\operatorname{div}_{m}}

\title{Sharp Sobolev inequality on  Finsler measure spaces with nonnegative weighted Ricci curvature \footnotetext{The work was partially supported by NNSFC (Nos.12471044, 12071423) and Zhejiang Provincial NSFC (No. LZ26A010004).}
}
\author{\small{Ranran Li and Qiaoling Xia}\\
{\small {\it School of Mathematical Sciences }}\\ {\small{\it  Hangzhou Dianzi University}}\\
 {\small {\it Hangzhou, 310018, Zhejiang Province, P.R.China}}\\
 {\small {\it E-mail: 2343070107@hdu.edu.cn; xiaqiaoling@hdu.edu.cn}}}
\date{}

\begin{document}

\maketitle
\begin{abstract}
In this paper, we establish a sharp Sobolev inequality on $n\, (\geq 2)$--dimensional forward complete and noncompact Finsler measure spaces $(M, F, \mathfrak m)$ with nonnegative weighted Ricci curvature ${\bf Ric}_N$ and having the Euclidean volume growth. The constant is sharp when $F$ is reversible. Further, we describe rigidity consequences of equality under certain conditions on $F$ and $\mathfrak m$. In particular, for a Berwald measure space $(M, F, \mathfrak m_{BH})$ with nonnegative Ricci curvature and having the Euclidean volume growth, if $F$ has finite reversibility and the equality in the sharp Sobolev inequality is attained by a nonzero admissible function, then $F$ is reversible, the asymptotic volume ratio is $1$ and $(M, F)$ is isometric to the Minkowski space. As an application of the Sobolev inequality, we derive the Faber-Krahn type inequality for the first Dirichlet eigenvalue of the Finsler $p$--Laplacian for $1<p<N$.


\end{abstract}

\section{Introduction}

Sobolev inequalities are fundamental tools in geometric analysis, partial differential equations and spectral theory. The classical $L^p$--sharp Sobolev inequality in $\mathbb R^n (n\geq 2)$ was established independently by Aubin \cite{Aubin} and Talenti \cite{Ta}, i.e., for any $1<p<n$ and a function $u: \mathbb R^n\rightarrow \mathbb R$ sufficiently smooth and decaying fast enough at infinity, it holds the sharp Sobolev inequality
\beq
\left(\int_{\mathbb{R}^n}|u|^{\frac{np}{n-p}}\,dx\right)^{\frac {n-p}{np}}
\leq \mathrm{AT}(n, p)\left(\int_{\mathbb{R}^n}|\nabla u|^p\,dx\right)^{1/p}, \label{sob-ineq-Rn} \eeq
where
\beq \mathrm{AT}(n, p): =\pi^{-\frac 12}n^{-\frac 1p}\left(\frac{p-1}{n-p}\right)^{1-1/p}\left(\frac{\Gamma(1+n/2)\Gamma(n)}{\Gamma(n/p)\Gamma(1+n-n/p)}\right)^{1/n} \label{AT} \eeq is the sharp constant. The nonzero extremal functions in (\ref{sob-ineq-Rn}) are $$u(x)=\pm \left(a+b|x-x_0|^{p/(p-1)}\right)^{1-n/p} $$ for some positive constants $a, b$ and $x_0\in \mathbb R^n$.

Inspired from this, the extensions of the sharp Sobolev inequality in the curved settings have been received considerable attentions (\cite{Au}, \cite{BK}, \cite{Br}, \cite{CRS}, \cite{CNV}, \cite{He}, \cite{Kr}, \cite{Le}, \cite{Lieb} etc. and references therein). For example, E. Hebey etc. established all kinds of Sobolev inequalities on compact or complete noncompact Riemannian manifolds under different curvature conditions and further introduced the AB--program to study the sharpness of these inequalities (\cite{He}). An interesting progress in this aspect was due to M. Ledoux, who proved that an $n$-dimensional complete Riemannian manifold with nonnegative Ricci curvature satisfying (\ref{sob-ineq-Rn}) is isometric to $\mathbb R^n$ (\cite{Le}). Further, the authors in \cite{Do-Xia} proved the weighted version of Ledoux's result. A breakthrough was due to S. Brendle, who established a sharp $L^1$-Sobolev inequality with a boundary term on compact domains $\Omega$ in complete and noncompact Riemannian manifolds $(M, g)$ with nonnegative Ricci curvature and positive asymptotic volume ratio $\Theta_g$ (see (\ref{AVR}) below with $N=n$) by the ABP approach. In the equality case, the function is constant, $\Omega$ is isometric to a Euclidean ball and $\Theta_g=1$. As a byproduct, he obtained the sharp isoperimetric inequality and its rigidity (\cite{Br}). After this, Balogh--Krist\'aly in \cite{BK} proved the sharp isoperimetric and Sobolev inequalities on an $n (\geq 2)$-dimensional complete and noncompact Riemannian manifold with nonnegative Ricci curvature and Euclidean volume growth by the optimal mass transport theory.

Finsler manifolds are a natural generalization of Riemannian manifolds. Recall that a {\it Finsler manifold} $(M, F)$ is a connected smooth manifold $M$ endowed with a Finsler metric $F$ (see Section 2 for the precise definition). In general, $F$ is nonreversible, i.e., $F(x, y)\neq F(x, -y)$. In this case, we define the reversibility of $F$ by $$\Lambda: =\sup_{x\in M}\Lambda_x, \ \ \ \  \Lambda_x: =\sup_{y\in T_xM\setminus\{0\}}\frac{F(x, -y)}{F(x, y)}.$$ Then $\Lambda\in [1, \infty]$ and $F$ is reversible if and only if $\Lambda=1$. Because of this, the distance function $d_F$ induced by $F$ is usually not symmetric and hence $(M, F)$ is not a metric space in usual sense. Moreover, the measure on $(M, F)$ can not be uniquely determined by the Finsler metric $F$ as in Riemannian case. Given a smooth measure $\mathfrak m$ on $(M, F)$, the triple $(M, F, \mathfrak m)$ is called a {\it Finsler metric measure space} ({\it Finsler measure space}, for short).

In recent years, some progress on functional inequalities on $n$-dimensional Finsler measure spaces has been made. For example, the authors in \cite{Oh} and \cite{Xia2} respectively gave non-sharp and sharp Sobolev inequalities on compact Finsler measure spaces with weighted Ricci curvature {\bf Ric}$_N$ bounded from below for some parameter $N\in [n, \infty)$ (see Section 2 for definition of {\bf Ric}$_N$).
For any $p>1$, Huang--Krist\'aly--Zhao obtained the uncertainty principle and Li--Xia obtained the generalized uncertainty principle on forward complete and noncompact Finsler manifolds under different conditions on the flag (or Ricci) curvature and S-curvature (\cite{HKZ}, \cite{LX}). Manini proved the sharp isoperimetric inequality on forward complete Finsler measure spaces with nonnegative {\bf Ric}$_N$ and Euclidean volume growth (\cite{Manini}).  A natural question is to study the (sharp) Sobolev inequality on forward complete and noncompact Finsler measure spaces. This is the motivation to write this paper.

Let $(M, F, \mathfrak m)$ be an $n (\geq 2)$--dimensional forward complete and noncompact Finsler measure space with {\bf Ric}$_N\geq 0$ for $N\in [n, \infty)$. We define the  {\it asymptotic volume ratio} of $(M, F, \mathfrak m)$ by
 \beq \label{AVR}
\operatorname{\Theta}:=\lim_{r\to\infty}\frac{m(B_r^+(x))}{\omega_N r^N},
\eeq
where $m(B_r^+(x))$ is the volume of a forward geodesic ball $B^+_r(x)$ with respect to $\mathfrak m$ and $\omega_N: =\pi^{N/2}/\Gamma(1+N/2)$. Note that $\omega_N$ is the Euclidean volume of the unit Euclidean ball $\mathbb B_1^N$ only when $N\in \mathbb N$. Since {\bf Ric}$_N\geq 0$, the function $\frac {m(B^+_r(x))}{r^N}$ is non-increasing in $r$ by Proposition \ref{prop21} below. Moreover, $\Theta$ does not depend on the choice of $x$ by Proposition \ref{prop22} below. Thus (\ref{AVR}) is well defined and $0\leq \Theta < \infty$. If $0<\Theta<\infty$, we say that the Finsler measure space $(M, F, \mathfrak m)$ has {\it Euclidean volume growth}.
In particular, when $\mathfrak m$ is the Busemann--Hausdorff measure $\mathfrak m_{BH}$ and $N=n$, we have $\lim_{r\to 0}\frac{m_{BH}(B_r^+(x))}{\omega_n r^n}=1$ (\cite[Lemma 5.2]{Shen1}, \cite[Lemma 6.4.2]{Xia3}) and hence $\Theta\in [0, 1]$.

 In this paper, we focus on the sharp Sobolev inequality on forward complete and noncompact Finsler manifolds with nonnegative weighted Ricci curvature and the Euclidean volume growth. For this, let us introduce a notation $\dot W^{1, p}(M)$ consisting of functions $u\in L^{p_N^*}(M)$ whose distributional derivatives satisfy $F^*(du)\in L^p(M)$, where $p_N^*:=Np/(N-p)$ for $1<p<N$. However, $F^*(-du)$ is not necessarily in $L^p(M)$, but it is in $L^p(M)$ whenever $\Lambda<\infty$. In this case, we adopt the convention:  $\|\max\{F^*(x, \pm du)\}\|_{L^p(M)}=+\infty$ if $\max\{F^*(x, \pm du)\}\notin L^p(M)$.

\begin{thm} \label{thm11} Let $(M, F, \mathfrak m)$ be an $n\,(\geq 2)$-dimensional forward complete and noncompact Finsler measure space with {\bf Ric}$_N\geq 0$ for $N\in [n, \infty)$ and having the Euclidean volume growth. Then, for any $1 < p < N$ and any function $u\in \dot{W}^{1, p}(M) \cap {\rm{Lip}}_{\rm{loc}}(M)$ with $\mathcal L^1(C_u)=0$,
\beq \left(\int_M |u|^{p_N^*}\,d\mathfrak m\right)^{1/p_N^*}\leq \Theta^{-1/N} \mathrm{AT}(N, p)\left(\int_M \max\{F^*(x, \pm du)^p\}\, d\mathfrak m\right)^{1/p}, \label{F-Sob-ineq}\eeq
where $\Theta$ is the asymptotic volume ratio and $AT(N, p)$ is defined by (\ref{AT}) in which $n$ is replaced by $N$ and $\mathcal L^1(C_u)$ is the Lebesgue measure for the set of critical values of $u$ in $\mathbb R$. Further, if $F$ is reversible, then the inequality (\ref{F-Sob-ineq}) is sharp. \end{thm}

Note that $u\in {\rm{Lip}}_{\rm{loc}}(M)$ with $\mathcal L^1(C_u)=0$ if $u\in C^n(M)$ by Sard's Theorem. Consequently, Theorem \ref{thm11} is true for any  $u\in \dot{W}^{1, p}(M) \cap C^n(M)$. It is also true for any radial function $u=f(r(x))$ in $\dot{W}^{1, p}(M)$ with $f\in C^1([0, \infty))$. Indeed, the critical values of $u$ are contained in $\{f(0)\}\cup f(\{s>0\mid f'(s)=0\})$. If $f'(r(x))\ne0$ and $u$ is differentiable at $x\ne o$, the local inverse of $f$ gives differentiability of $r$, and $F^*(dr)=1$ by Proposition \ref{prop24*}. The claim follows from the one-dimensional Sard theorem. In particular, when $F$ is Riemannian, $F^*(du)=F^*(-du)$; if $\mathfrak m$ is the Riemannian volume measure, then ${\bf Ric}_N={\bf Ric}$. Theorem \ref{thm11} is regarded as an extension of the Riemannian (specially, Euclidean) sharp Sobolev inequality  (\cite{Aubin}, \cite{Ta}, \cite{BK}). Further, we characterize its rigidity as follows.

\begin{thm} \label{thm12} Let $(M, F, \mathfrak m)$ be as in Theorem \ref{thm11}. Assume that $F$ has finite reversibility $\Lambda$ and that  $\lim_{r\rightarrow 0}{m(B_r^+(x))}/{(\omega_Nr^N)}=1$ for any $x\in M$. For any $1 < p < N$, if there exists a nonzero function $u\in \dot{W}^{1, p}(M)\cap {\rm{Lip}}_{\rm{loc}}(M)$ with $\mathcal L^1(C_u)=0$ satisfying the equality in \eqref{F-Sob-ineq}, then $N=n$, $\mathfrak m=\mathfrak m_{BH}$,  $\Theta=1$, $\mathfrak i_x=+\infty$ for any $x\in M$ and $F$ is of zero flag curvature and zero S-curvature.
Moreover, there exists a point $o\in M$ such that $\Lambda_o=1$ and the extremal function $u$ is given by
\beq |u(x)|=\left(a+br(x)^{p'}\right)^{1-\frac{N}{p}}, \label{u-func}\eeq  where $a, b$ are positive constants, $p': = \frac{p}{p-1}$ and $r(\cdot): =d_F(o, \cdot)$ is the distance function from $o$ induced by $F$.
\end{thm}

For a Berwald space $(M, F, \mathfrak m_{BH})$ equipped with the Busemann Hausdorff measure $\mathfrak m_{BH}$, S-curvature ${\bf S} \equiv 0$ (\cite[Proposition 7.3.1]{Shen2} or \cite[Proposition 4.2.5]{Xia3}).  Thus ${\bf Ric}_N$ is reduced to the usual Ricci curvature {\bf Ric}.

\begin{thm}\label{thm13}
Let $(M, F)$ be an \(n(\ge 2)\)-dimensional forward complete and noncompact Berwald space with finite reversibility  and nonnegative Ricci curvature,
and $\mathfrak m: =\mathfrak m_{BH}$ be the Busemann Hausdorff measure on $(M, F)$ having the Euclidean volume growth for some $N\in [n, \infty)$. For any $1 < p < N$, if there exists a nonzero function $u\in\dot{W}^{1, p}(M)\cap {\rm{Lip}}_{\rm{loc}}(M)$ with $\mathcal L^1(C_u)=0$ satisfying the equality in \eqref{F-Sob-ineq},  then $N=n$,  $\Theta =1$,  $F$ is reversible and $(M, F)$ is isometric to a Minkowski space.
\end{thm}

The proof of Theorem \ref{thm11} is based on the technique of classical Schwarz symmetrization (or rearrangement), which is widely used in PDE and geometric analysis, such as, the Polya--Szeg\H{o} principle, Talenti's comparison theorem and the estimates of the eigenvalues (e.g. Faber-Krahn inequality) etc. (\cite{Ke}). Since the geometric analysis on Finsler spaces is actually the anisotropic analysis, different from the Riemannian or Euclidean setting,  we need develop an anisotropic symmetrization procedure from the Finsler measure space $(M, F, \mathfrak m)$ to the weighted Minkowski space $(\mathbb{R}^n, H, \mu)$,  where the weighted measure $\mu$ is suitably chosen to match the dimension parameter $N$. This requires a careful construction of the model space $(\mathbb{R}^n, H, \mu)$. After this, we establish the sharp anisotropic Sobolev inequality (see Proposition \ref{prop32}). Moreover, we prove the P\'olya--Szeg\H{o} type inequality and characterize its rigidity (Theorem \ref{thm41}), which relates the energy on $(M, F, \mathfrak m)$ to that on $(\mathbb{R}^n, H, \mu)$, depending on an application of sharp isoperimetric inequality for a bounded set on Finsler manifolds, established by Manini \cite{Manini} and extended to a Borel set with finite measure in present paper (see Theorem \ref{thm21} below). The sharp Sobolev inequality is essentially a combination of these two inequalities and the Talenti-type bubbles in the model space provide the test functions for the proof of sharpness in the reversible case. The proofs of Theorems \ref{thm12}--\ref{thm13} depend on the rigidity characterizations of the anisotropic Sobolev inequality and the P\'olya--Szeg\H{o} inequality, and applications of the volume comparison and Laplacian comparison Theorems. It is worth mentioning that Krist\'aly et al. established the Hardy--Soblev type inequality on an $n$--dimensional complete, noncompact and reversible Finsler manifold with Ric$_n\geq 0$ and $\Theta\in (0, 1]$ via the anisotropic symmetrization (\cite[Theorem 1.3]{KMM}). Moreover, in the common range of hypotheses, the forward rearrangement inequality in \cite[(2.21)]{Kristaly}, applied to $|u|$, gives the inequality part of Theorem 5.1, since $F^*(-d|u|)\leq\max\{F^*(du),F^*(-du)\}$ a.e.. This result partially overlaps with that in \cite{Kristaly}, but our proof strategy differs from that in \cite{Kristaly}.  Further, Equality in this pointwise comparison is used to prove reversibility at the common center of the level sets, and hence global reversibility in the Berwald case. Finally, we give an application of Theorem \ref{thm11}.

For any bounded domain $\Omega$ (i.e., bounded connected open set) in $(M, F, \mathfrak m)$,  the first Dirichlet eigenvalue of the Finsler $p$-Laplacian is defined by
\beqn  \lambda_{1, p}(\Omega):= \inf_{u\in W_0^{1,p}(\Omega)\setminus\{0\}}\frac{\displaystyle\int_\Omega F^*(x, du)^p\,d\mathfrak m} {\displaystyle\int_\Omega |u|^p\,d\mathfrak m}, \eeqn where $W_0^{1, p}(\Omega)=\overline {C_0^\infty(\Omega)}$ with respect to the pseudo-norm $\|u\|_{1, p}=\|u\|_{L^p(\Omega, \mathfrak m)}+\|F^*(du)\|_{L^p(\Omega, \mathfrak m)}$. By Theorem \ref{thm11}, we derive the Faber-Krahn type inequality of the first Dirichlet eigenvalue for the Finsler $p$-Laplacian as follows.

\begin{thm}\label{thm14}
Let $(M, F, \mathfrak m)$ be the same as in Theorem \ref{thm11}, and let $\Omega\subset M$ be a bounded domain. Set $\Lambda_\Omega:=\sup_{x\in\overline\Omega}\Lambda_x$. Then, for any $1<p<N$, the first Dirichlet eigenvalue $\lambda_{1, p}$ of the Finsler $p$--Laplacian satisfies
\beq \label{FK}
 \lambda_{1,p}(\Omega)\ge\left(\Lambda_\Omega \cdot \operatorname{AT}(N, p)\right)^{-p} \left(\frac{\Theta}{m(\Omega)}\right)^{p/N}.\eeq
\end{thm}
The lower bound estimate in Theorem \ref{thm14} is not sharp in general even if $F$ is reversible. See Section \ref{section7} for more details.
The paper is organized as follows. In Section 2, we recall the necessary preliminaries on Finsler geometry, including weighted Ricci curvature, the Bishop-Gromov volume comparison, and the coarea formula etc..  Section 3 is devoted to the sharp isoperimetric inequality for Borel sets with finite measure on Finsler measure spaces. In Section 4, we introduce the weighted Minkowski measure space and prove the sharp radial Sobolev inequality. Section 5 develops the anisotropic symmetrization and proves the sharp P\'olya--Szeg\H{o}-type inequality and its rigidity. In Sections 6 and 7, we prove Theorem 1.1 and Theorems 1.2--1.3, respectively. Finally, we give an application of Theorem 1.1 and prove Theorem 1.4 in Section 8.

\section{Preliminaries}
In this section, we briefly recall some definitions and notations in Finsler geometry. We refer to \cite{BCS},  \cite{Shen2} for the basic theory on Finsler geometry and to \cite{Ohta},  \cite{Xia3} for some recent progress.
\subsection{Finsler metrics, curvatures and measures}

Let $V$ be an $n$--dimensional vector space. A {\it Minkowski norm} $H$ on $V$ means a nonnegative function $H: V\rightarrow [0, \infty)$ such that (i) $H$ is $C^\infty$ on $V\setminus\{0\}$ and $H(y)=0$ if and only if $y=0$ for any $y\in V$; (ii) $H(\lambda y)=\lambda H(y)$ for all $\lambda>0$ and $y\in V$; (iii) for any $y=(y^i)\in V\setminus\{0\}$, the matrix  $(g_{ij}) := \left( \frac{1}{2} [H^2]_{y^i y^j} \right)$ is positive definite. In this case, $(V, H)$ is called a {\it Minkowski space}. If $H(\lambda y)=|\lambda | H(y)$ for all $\lambda\in \mathbb R$ and $y\in V$, then $H$ is said to be {\it absolutely homogeneous}.

Let $M$ be an $n$--dimensional connected smooth manifold and $TM$ (resp. $T^*M$)  its tangent (resp. cotangent) bundle. A nonnegative function $F: TM\to [0,\infty)$ is called a {\it Finsler metric} if $F$ is $C^\infty$ on $TM \setminus \{0\}$ and  $F_x=F\mid_{T_xM}$ is a {\it Minkowski norm} on $T_xM$  for each $x\in M$. The pair $(M, F)$ is called a {\it Finsler manifold}. In general, $F(x, y)\neq F(x, -y)$ for $(x, y)\in TM$. We define the reversibility of $F$ as in the introduction. Obviously, $1\le \Lambda\le +\infty$ and $F$ is reversible if and only if $\Lambda=1$.

Given a Finsler metric $F: TM\rightarrow [0, \infty)$,  we define the dual $F^*: T^*M\to [0, \infty)$ of $F$ by
$$F^*(x, \xi):=\sup_{y\in T_xM\setminus\{0\}}\frac{\xi(y)}{F(x, y)}.$$  Then $F^*$ is also a Finsler metric, called the {\it Finsler dual metric} of $F$.
\begin{lem} \label{lem21} For any $(x, \xi)\in T^*M$, we have $$F^*(x, \xi)=\sup_{F(x, y)=1}\xi(y)=\sup_{F(x, y)\leq 1}\xi(y).$$ \end{lem}
\begin{proof} The first equality follows from the positive homogeneity of $F$.
 The inequality is immediate: $\sup_{F(x,y)=1}\xi(y)\leq\sup_{F(x,y)\leq1}\xi(y)$. Conversely, let $y\in T_xM$ satisfy $F(x,y)\leq1$. If $\xi(y)\leq 0$, the claim follows from $F^*(x,\xi)\geq0$. If $\xi(y)>0$, then $y\ne0$. Setting $v=y/F(x, y)$, we have $F(x,v)=1$ and
\beqn
\xi(y)=F(x,y)\xi(v)\leq\xi(v)\leq\sup_{F(x, w)=1}\xi(w)=F^*(x,\xi).
\eeqn
Taking the supremum over all $y$ with $F(x, y)\leq1$ proves the reverse inequality. \end{proof}

Similarly, the reversibility of $F^*$ is defined by
\beqn
\Lambda^*:=\sup_{(x, \xi)\in T^*M\setminus\{0\}}\frac{F^*(x, -\xi)}{F^*(x, \xi)}. \eeqn
It is known that $\Lambda=\Lambda^*$ (\cite{Xia3}, Lemma 2.1.1).

For any $x_1,x_2\in M$, the distance from $x_1$ to $x_2$ induced by $F$ is defined by
$$d_F(x_1,x_2):=\inf_{\gamma}\int_0^1 F(\gamma(t),\dot\gamma(t))\,dt,$$
where the infimum is taken over all piecewise $C^1$-curves $\gamma:[0,1]\to M$ with $\gamma(0)=x_1$ and $\gamma(1)=x_2$. This distance $d_F$ satisfies the usual properties of distance function except for the symmetry, i.e., $d_F(x_1, x_2)\neq d_F(x_2, x_1)$ unless $F$ is reversible. In particular, $d_F(x_1, x_2)\geq 0$ and $d_F(x_1, x_2)= 0$ if and only if $x_1=x_2$.   Let
\beqn
B_r^+(x):=\{z\in M\mid d_F(x,z) < r\},\qquad
B_r^-(x):=\{z\in M\mid d_F(z,x) < r\}.
\eeqn
They are respectively called the {\it forward geodesic ball} and {\it backward geodesic ball} on $(M, F)$. If $F$ is reversible, these two geodesic balls coincide.


A curve $\gamma:[0,l]\to (M, F)$ is called a {\it geodesic} if it is a locally minimizing $C^1$-curve of constant speed.
For any $x\in M$ and $y\in T_xM$, there is a unique minimal geodesic $\gamma:(-\varepsilon, \varepsilon)\to M$ with $\gamma(0)=x$ and $\dot\gamma(0)=y$ for small $\varepsilon>0$. For any $y\in S_xM: =\{y\in T_xM\mid F(x,y)=1\}$, the cut value $i_y$ of $y$ is defined by
\beqn
{i}_y:=\sup\left \{r\in \mathbb{R}^+\mid \text{the segment } \gamma_y|_{[0,r]} \text{ is globally minimizing}\right \}.
\eeqn
The injectivity radius at $x$ is then $\mathfrak i_x:=\inf_{y\in S_xM}  i_y$. The cut locus of $x$ is given by $\mathcal{C}_x:=\{\gamma_y(i_y)| y\in S_xM \text{ with}\  i_y<\infty\}$, which is closed and has null measure. Consequently, the forward distance function $r(\cdot):=d_F(o,\cdot)$ from a fixed point $o\in M$ is locally Lipschitz on $M$ and smooth on $M\setminus(\{o \}\cup \mathcal{C}_{o})$, and satisfies $F^*(x, dr)=1$ a.e. on $M$. A Finsler manifold $(M, F)$ is said to be {\it forward complete} (resp. {\it backward complete}) if each geodesic defined on $[0, l)$ (resp. $(l, 0]$) can be extended to a geodesic defined on $[0, +\infty)$ (resp. $(-\infty, 0]$). These two kinds of completeness are not equivalent in general unless $\Lambda<\infty$.

 Let $\pi: TM\setminus\{0\}\rightarrow M$ be the projection. The pull-back $\pi^*TM$ admits a unique linear connection, which is called the {\it Chern connection}. Given a nonzero smooth vector field $V$ on $M$, the Chern connection $D$ is determined by the following equations
\begin{eqnarray} & &\ \ \ \ \ \ \ \ \ \ \ \ \ \ \ D^V_XY-D^V_YX=[X, Y], \label{torsionfree}\\
& &Zg_V(X, Y)=g_V(D_Z^VX,Y)+g_V(X, D_Z^VY)+2C_V(D_Z^VV, X,Y) \label{compatibility}\end{eqnarray} for any vector fields $X, Y, Z$ on $M$, where $g_V=g_{ij}(\cdot, V)dx^i\otimes dx^j$, called the {\it weighted Riemannian metric} induced by $F$, and
\beqn C_V(X, Y, Z):=C_{ijk}(V)X^iY^jZ^k=\frac 14\frac{\partial^3F^2(x, V)}{\partial V^i\partial V^j\partial V^K}X^iY^jZ^k \eeqn is the {\it Cartan tensor} of $F$. $D^V_XY$ is called the {\it covariant derivative} with respect to the reference vector $V$. Obviously, $C_V(V, \cdot, \cdot)=0$.
Let $\Pi_x:={\rm{span}}\{V_x, W_x\}\subset T_xM$. The {\it flag curvature} of $F$ with the flag pole $V$ is defined by
\beqn\mathbf{K}(x, V; W)=\frac{g_V(R^V(V, W)W, V)}{g_V(V,V)g_V(W, W)-g_V(V, W)^2},\eeqn where $R^V$ is the {\it Riemannian curvature tensor} defined by
$$ R^V(X, Y)Z:=D^V_XD^V_Y Z-D^V_Y D^V_X Z-D^V_{[X, Y]}Z. $$
The {\it Ricci curvature} is defined by
\beqn\mathbf {Ric}(x, V):=F^2(x, V)\sum_{i=1}^{n-1}\mathbf {K}( x, V; e_i),\eeqn where $e_1, \cdots, e_{n-1}, \frac V{F(V)}$ form the orthonormal basis of $T_xM$ with respect to $g_V$. We say that {\it $\mathbf {Ric}\geq (n-1)k$} for some $k\in \mathbb R$ if $\mathbf {Ric}(x, V)\geq (n-1)kF^2(x, V)$  for all $(x, V)\in TM\backslash\{0\}$.

Given a smooth measure $m$, $(M, F, m)$ is said to be a {\it Finsler (metric) measure space}. Note that the measure on $(M, F)$ is not uniquely determined by $F$. One of the most frequently used measures is the Busemann--Hausdorff measure $\mathfrak m_{BH}$, determined by
\beqn
d\mathfrak m_{BH}:=\frac{\operatorname{Vol}(\mathbb{B}_1^n)}{\operatorname{Vol}\{y=(y^i)\in\mathbb{R}^n\mid F(y)<1\}}\,dx,
\eeqn
where $\operatorname{Vol}$ means the Euclidean volume and $\mathbb{B}_1^n$ is the unit Euclidean ball in $\mathbb R^n$. The form $dm_{BH}$ is just the Riemannian volume form when $F$ is Riemannian. In the sequel, we denote by $ m(\Omega)=\int_\Omega d\mathfrak m$, the volume of a measurable set $\Omega\subset M$ with respect to a smooth measure $\mathfrak m$. In particular,  $ m_{BH}(\Omega)=\int_\Omega d\mathfrak m_{BH}$.  Let $d\mathfrak m=\sigma(x)dx$. Then the {\it distortion} $\tau$ of $F$ is defined by
$$\tau(x, y):= \log\frac{\sqrt{\det(g_{ij}(x, y))}}{\sigma(x)}.$$
 Let $\gamma$ be a geodesic with $\gamma(0)=x$ and $\dot{\gamma}(0)=y\in T_xM\setminus\{0\}$. The {\it S-curvature} $\mathbf S$ (resp. $\dot{\mathbf S}$) is defined as a rate of change of the distortion $\tau$ (resp. $\mathbf S$) along the geodesic $\gamma(t)$, i.e., $$\mathbf S(x, y)=\frac d{dt}\tau(\gamma(t), \dot\gamma(t))|_{t=0}, \ \ \ \ \dot{\mathbf S}(x, y)=\frac d{dt}\mathbf S(\gamma(t), \dot\gamma(t))|_{t=0}.$$
 The ${\bf S}$ and $\dot{\bf S}$ are non-Riemannian quantities. If $(M, F)$ is a Berwald space endowed with the Busemann Hausdorff measure $\mathfrak m_{BH}$, then $\mathbf S\equiv 0$ (\cite{Shen2}).

Given a vector $y\in T_xM\setminus\{0\}$, S. Ohta in \cite{Oh} defined the {\it weighted Ricci curvature} involving a parameter $N\in (n, \infty)$ by
\beqn
{\bf Ric}_N(x, y):={\bf Ric}(x, y)+\dot{\bf S}(x, y)-\frac{{\bf S}^2(x, y)}{N-n}.\eeqn   Also we define  {\bf Ric}$_\infty(x, y)= {\bf Ric}(x, y)+\dot{\bf S}(x, y)$ as a limit and
$$ {\bf Ric}_n(x, y)=\lim\limits_{N\rightarrow n}{\bf Ric}_N=\left\{\begin{array}{ll} {\bf Ric}(x, y)+\dot{\bf S}(x, y), & {\rm if }\  {\bf S}(x, y)=0,\\
-\infty, & {\rm if }\ {\bf S}(x, y)\neq 0.\end{array}\right.$$

We say that ${\bf Ric}_N\ge K$ for some $K\in\mathbb{R}$ if ${\bf Ric}_N(x, y)\ge K F^2(x, y)$ for all $y\in T_xM$.
In particular,  {\bf Ric}$_N\geq K$ on an $n(\geq 2)$--dimensional forward or backward complete Finsler measure space $(M, F, \mathfrak m)$ is equivalent to that $(M, F, \mathfrak m)$ satisfies the curvature--dimension condition $\mathrm{CD}(K, N)$ in metric measure spaces (\cite{Oh}). For the curvature--dimension condition CD$(K, N)$ in metric measure spaces, we refer to \cite{LV} and \cite{Sturm1}--\cite{Sturm2}. The following Bishop-Gromov volume comparison theorem plays an important role in the subsequent arguments.
\begin{prop} [\cite{Ohta}] \label{prop21}  Let $(M, F, \mathfrak m)$ be a forward complete Finsler measure space satisfying {\bf Ric}$_N\geq 0$ for $N\in [n, \infty)$. Then we have
\beqn \frac{m(B_R^+(x))}{R^N}\leq \frac {m(B_r^+(x))}{r^N}\eeqn
for all $x\in M$ and $0 <r <R$.  In particular, $m(B_R^+(x)\leq C R^N$ for any $R>\varepsilon>0$, where $C=m(B_\varepsilon^+(x))/\varepsilon^N >0$. If $\lim_{r\to 0} \frac {m(B_r^+(x))}{r^N}=1$, then  $m(B_R^+(x)\leq C' R^N$ for any $R>0$ and some $C'>0$.
\end{prop}

Proposition \ref{prop21} shows that $ {m(B_r^+(x))}/{r^N}$ is nonincreasing in $r$ when {\bf Ric}$_N\geq 0$. Thus the asymptotic volume ratio $\Theta:=\Theta_F$ on $(M, F, m)$ defined by (\ref{AVR}) is well defined and $0\leq \Theta < +\infty$. Further, the definition of $\Theta$ is independent of the choices of the center $x$ as follows.
\begin{prop} \label{prop22}  $\Theta$ is independent of the center $x\in M$ for the forward geodesic balls $B_r^+(x)$.
\end{prop}
\begin{proof} For any two fixed points $x_1, x_2\in M$ and $r > 0$,  we have $B^+_r(x_2)\subset B^+_{r+d_F(x_1,  x_2)}(x_1)$  by the triangle inequality. From this, one obtains
\beqn
\lim_{r\to\infty} \frac{ m\left(B_r^+(x_2)\right)}{r^N} &\le & \lim_{r\to\infty} \frac{m\left(B_{r+d_F(x_1, x_2)}^+(x_1)\right)}{r^N} \\
&\le & \lim_{r\to\infty}\left\{ \frac{m\left(B_{r+d_F(x_1, x_2)}^+(x_1)\right)}{\left(r+d_F(x_1, x_2)\right)^N} \cdot \frac {\left(r+d_F(x_1, x_2)\right)^N}{r^N} \right\} \\
&= & \lim_{\widetilde r\to\infty}\frac{ m\left(B_{\widetilde r}^+(x_1)\right)}{\widetilde r^N}, \eeqn where $\widetilde r:=r+d_F(x_1, x_2)$. Thus
$\lim_{r\to\infty} \frac{ m\left(B_r^+(x_2)\right)}{r^N} \le \lim_{r\to\infty} \frac{ m\left(B_r^+(x_1)\right)}{r^N}.$  Since $x_1$ and $x_2$ are arbitrary, exchanging $x_1$ and $x_2$ yields the reverse inequality. Thus $\Theta$ is independent of the choice of $x$. \end{proof}


\subsection{Co-area formula} \label{sec22}

 Let $(M, F)$ be a Finsler manifold. We define the {\it Legendre transform} $\mathcal L: T^*M \rightarrow TM$ associated with $F$ and its dual norm $F^*$, that is, a transformation $\mathcal L$ from $T_x^*M$ to $T_xM$,  defined by $\mathcal L(x, \xi)=y$ , where $y\in T_xM$ is the unique vector such that $F(x, y)=F^*(x, \xi)$ and $\xi(y)=F^2(y)$. It is a diffeomorphism from $T^*M\setminus\{0\}$ to $TM\setminus\{0\}$ (\cite{Shen2}, \cite{Xia3}). For a $C^1$ function $u :M \rightarrow \mathbb R$,  the {\it gradient} $\nabla u$ of $u$ is defined by $\nabla u(x) :=\mathcal L(du(x))$. Locally,
\beqn
\nabla u:=\left\{\begin{array}{ll}
                 g^{ij}(\nabla u)\frac{\partial u}{\partial x^i}\frac{\partial}{\partial x^j} &  x\in M_u,\\
                 0 &  x\in M\setminus M_u,   \end{array}\right.   \eeqn
where $M_u=\{x\in M|du(x)\neq 0\}$ and $(g^{ij}(y))=(g_{ij}(y))^{-1}$.  We remark that $\nabla(-u)\neq - \nabla u$ in general. If $u\in C^\infty(M)$, then $\nabla u$ is only continuous on $M$, but smooth on $M_u$. Moreover $F(x, \nabla u)=F^*(x, du)$.

 For $u\in W^{1, 2}(M)$, the {\it Finsler Laplacian} $\Delta$ of a function $u$ on $M$ is defined by
\beqn \int_M\varphi\Delta udm=-\int_M d\varphi(\nabla u)dm, \qquad \phi\in C^\infty_0(M). \eeqn  For $u\in C^2(M)$,  $\Delta u$ can be expressed on $M_u$ by
\beq \Delta u=\frac 1{\sigma}\frac{\partial}{\partial x^i}\left(\sigma g^{ij}(\nabla u)\frac {\partial u}{\partial x^j}\right).\label{lap-formula}\eeq
The {\it Hessian} of $u$ is defined by
 \begin{eqnarray}\nabla^2u(X,Y)=g_{\nabla u}(D_X^{\nabla u}\nabla u, Y)\label{Hessian}\end{eqnarray} for $x\in M_u$ and $X, Y\in T_xM$. We can check that $\nabla^2u(X, Y)$ is symmetric with respect to $X$ and $Y$ and $\Delta u=\mbox{tr}_{\nabla u}{\nabla^2 u}-S(\nabla u)$ on $M_u$ (\cite[Lemma 6.1.1]{Xia3}).
The following co-area formula is very important in the subsequent arguments.
\begin{prop}[\cite{Shen2}] \label{prop23} Let $u$ be a locally Lipschitz,  piecewise $C^1$ function on an $n$--dimensional Finsler measure space $(M, F, \mathfrak m)$, whose level sets $u^{-1}(t)$ are compact regular hypersurface for a.e. $t\in \mathbb R$, then, for any continuous function $f$ on $M$, one has
\beq \label{coarea}
\int_M f\, F^*(x, du(x))\, d\mathfrak m= \int_{-\infty}^\infty \left(\int_{u^{-1}(t)} f\,d\nu\right)dt,
\eeq  where $d\nu$ is the area measure on the regular level set $u^{-1}(t)$ induced by $d\mathfrak m$ with respect to the unit normal $\mathbf n:=\frac {\nabla u}{F(\nabla u)}$ with respect to $g_{\mathbf n}$.
\end{prop}

 In particular, letting $f=1$ and using $F(x, \nabla u)=F^*(x, du)$ yield
\beq \int_M F(x, \nabla u(x))\, d\mathfrak m= \int_{-\infty}^\infty  \left(\int_{u^{-1}(t)}\,d\nu\right) dt. \label{coarea-1}\eeq

\begin{rem} \label{rem21} {\rm Denote by Lip$_{\rm{loc}}(M)$ the set of locally Lipschitz functions on a Finsler manifold $(M, F)$. Given a smooth measure $\mathfrak m$ on $(M, F)$, write $dm=\rho(x)dV_{g_0}$, where $\rho>0$ and $g_0$ is a fixed auxiliary Riemannian metric on $M$. For any $f\in$ Lip$_{\rm{loc}}(M)$, let $D_f$ denote the set of differentiability points of $f$, and put
\beqn M_f:=\{x\in D_f\mid df(x)\ne0\},\qquad C_f:=\{f(x)\mid x\in D_f,\ df(x)=0\}.\eeqn
By the coarea formula for locally Lipschitz functions on $(M, g_0)$ (\cite{Fed, CL}), for a.e. $t\in\mathbb R$, $f^{-1}(t)\cap M_f$ is countably $(n-1)$-rectifiable. On this set define the induced area measures
\beqn d\nu_t^\pm:=\rho(x)\frac{F^*(x,\pm df(x))}{|df(x)|_{g_0}}\,d\mathcal H_{g_0}^{n-1}.\eeqn
For the positive sign this agrees with the area measure in Proposition \ref{prop23} at regular levels. For any nonnegative Borel function $g$, the generalized coarea formula gives
\beqn \int_M gF^*(x,\pm df)\,dm=\int_{-\infty}^\infty \left(\int_{f^{-1}(t)\cap M_f}g\,d\nu_t^\pm\right)dt.\eeqn

Let $\mu_f(t):=m(\{f>t\})$ and define the measure $\lambda_f(B):=m((M\setminus M_f)\cap f^{-1}(B))$ for Borel sets $B\subset\mathbb R$. Applying the preceding formula to the noncritical part of $\{f>t\}$ gives
\beq \mu_f(t)=\lambda_f((t,\infty))+\int_t^\infty\left(\int_{f^{-1}(s)\cap M_f}\frac{1}{F^*(x,\pm df)}\,d\nu_s^\pm\right)ds.\label{coarea-2}\eeq
Assume that $\mu_f$ is finite on an open interval and that $\mathcal L^1(C_f)=0$. By Rademacher's theorem, $m(M\setminus D_f)=0$ and hence
\beqn \lambda_f(\mathbb R\setminus C_f)= m\left(\{x\in D_f\mid df=0\})\cap f^{-1}\big(\mathbb R\setminus C_f\big)\right)+m\left((M\setminus D_f)\cap f^{-1}\big(\mathbb R\setminus C_f\big)\right)=0.\eeqn
 So $\lambda_f$ is concentrated on a Lebesgue null set containing $C_f$. On the interval under consideration $\lambda_f$ is locally finite and singular, and its tail function (finite) has derivative zero a.e. (\cite[Theorem 3.22, Proposition 3.33]{Fo}). By (\ref{coarea-2}), we have
\beq -\mu_f'(t)=\int_{M_f\cap f^{-1}(t)}\frac{1}{F^*(x,\pm df)}\,d\nu_t^\pm\quad\text{for a.e. }t.\label{mu-deriv}\eeq } \end{rem}

In particular, we have the following coarea formula for the distance function.
\begin{prop}\label{prop24*} Let $(M, F, \mathfrak m)$ be an $n$--dimensional Finsler measure space and let $r(\cdot) =d_F(o, \cdot)$ be the distance function from a point $o\in M$. Then, for any integrable function $g$ on $M$, one has
\beq \label{coarea-r}
\int_M g\, F^*(x, dr(x))\, d\mathfrak m=\int_{-\infty}^{\infty}
\left(\int_{r^{-1}(t)\cap M_r}g\,d\nu_t^+\right)dt. \eeq  Further, on any open interval in $(0, \infty)$ on which $\mu_r(t): =m\big(\{x\in M\mid r(x)>t\}\big)<\infty$, then
\beq  \label{mu-deriv-r}
-\mu_r'(t)=\int_{r^{-1}(t)\cap M_r}\frac{1}{F^*(x, d r(x))}\,d\nu_t^+, \qquad  {\rm{for\ a.e.}}\,t>0. \eeq
\end{prop}
\begin{proof} It is a standard fact that $r$ is locally Lipschitz and differentiable a.e. on $M$, with $F^*(dr)=1$ a.e. on $M$.  Thus (\ref{coarea-r}) follows from the generalized coarea formula in Remark \ref{rem21}.
Further, let $D_r$ be the set of differentiability points of $r$. Then $m(M\setminus D_r)=0$, and $F^*(dr)=1$ at any differentiability point outside $o$. Note that
$$M\setminus M_r=(M\setminus D_r) \cup \{x\in D_r\mid dr=0\}=(M\setminus D_r)\cup \{o\}.$$
Hence $m(M\setminus M_r)=0$, which implies that $\lambda_r(B)=m((M\setminus M_r)\cap r^{-1}(B))$ vanishes for any Borel set $B\subset\mathbb R$, i.e., $\lambda_r=0$. Thus (\ref{coarea-2}) gives (\ref{mu-deriv-r}) on intervals on which $\mu_r$ is finite.
\end{proof}


\section{Isoperimetric inequality}

In this section, we first recall the sharp isoperimetric inequality for any bounded subset on Finsler measure spaces $(M, F, \mathfrak m)$ established in \cite{Manini}, and then give a more general sharp isoperimetric inequality for a Borel subset $\Omega$ with $m(\Omega)<\infty$ on $(M, F, \mathfrak m)$.

For any $f\in {\rm{Lip}}_{\rm{loc}}(M)$,  the {\it descending slope} and the {\it ascending slope} of $f$ at $x\in f^{-1}(\mathbb R)$ are defined by
\beqn \partial^-f(x): = \lim\sup_{y\rightarrow x}\frac{(f(x) - f(y))^+}{d_F(x, y)}, \ \ \ \  \partial^+f(x) : =\limsup_{y\rightarrow x}\frac{(f(y) - f(x))^+}{d_F(x, y)}. \eeqn Both slopes are set to be zero on $M\setminus f^{-1}(\mathbb R)$. Moreover, the slopes satisfy calculus rules in the $\mathfrak m$-a.e. sense (see \cite[Appendix A]{Manini}).
 Note that $|\partial^+f|(x)\neq |\partial^-f|(x)$ in general because of nonreversibility of $F$. At points where $f$ is differentiable,  the slope can be calculated as $|\partial^{\pm}f|(x)=F(x, \nabla (\pm f))=F^*(x, \pm df)$. For simplicity, we use $\partial f$ instead of $\partial^- f$ in the following.

For a Borel subset $\Omega\subset M$, we define its {\it perimeter} $\mathcal P(\Omega)$ by relaxing the slope integral at its characteristic function, namely,
\beq \mathcal P(\Omega): =\inf\left\{\liminf_{n\rightarrow \infty}\int_{M} |\partial f_n|d\mathfrak m\mid f_n\in {\rm{Lip}}_{\rm{loc}}(M) \ {\rm{and}}\ f_n\rightarrow {\bf 1}_\Omega \ {\rm{in}}\ L^1_{\rm{loc}}(M, \mathfrak m)\right\}. \label{Perimeter} \eeq
Then the map $\Omega\mapsto \mathcal P(\Omega)$ is lower semicontinuous with respect to the $L^1_{\rm loc}(M)$ convergence. For a Borel set \(\Omega\subset M\) with \(m(\Omega)<\infty\), the forward Minkowski content of $\Omega$ is defined by
\beqn \mathfrak m^+(\Omega): =\liminf_{\varepsilon\to 0+}\frac{m(B_{\varepsilon}^+(\Omega))-m(\Omega)}{\varepsilon}, \qquad B^+_{\varepsilon}(\Omega):=\bigcup_{x\in \Omega}B^+_\varepsilon(x).\eeqn
In general, $\mathcal P(\Omega)$ and $\mathfrak m^+(\Omega)$ need not coincide. On a forward complete manifold, $\mathcal P(\Omega)$ is the
relaxation of the forward Minkowski content with respect to the $L^1(M,\mathfrak m)$ convergence of characteristic
functions \cite[Appendix B]{Manini}.

In a relatively compact coordinate chart, write $d\mathfrak m=\sigma(x)\,dx$.  The descending slope gives the anisotropic integrand $\varphi(x,\xi)=\sigma(x)F^*(x,-\xi)$. By the relaxation and duality formulas for anisotropic total variation \cite[Section~1]{CGN} and the measure property of the relative perimeter \cite[Theorem~A.2]{Manini}, \eqref{Perimeter} is equivalent to
\beq \label{Perimeter*}
\mathcal P(\Omega)=\sup\left\{\int_\Omega\divm X\,d\mathfrak m\;\middle|\; X\in C_0^\infty(TM),\ F(X)\leq 1\right\}.\eeq

With $d\mathfrak m=\rho\,dV_{g_0}$ as in Remark~\ref{rem21},  the structure theorem for sets of finite perimeter and the polar representation of anisotropic total variation \cite[Theorem~2.6 and Definition~2.13]{FS} give
\beqn
\mathcal P(\Omega)=\int_{\partial^*\Omega}\rho(x)F^*(x,n_{g_0}^{\flat})\,d\mathcal H_{g_0}^{n-1}
\eeqn
for any set $\Omega$ of locally finite perimeter, where $\partial^*\Omega$ is its reduced boundary and $n_{g_0}^{\flat}$ is the outward $g_0$-unit conormal vector. If $\Omega$ has a smooth boundary, we have $\mathcal P(\Omega)=\int_{\partial\Omega}d\nu$ by the divergence lemma, where $d\nu=i^*(\nu \rfloor d\mathfrak m)$, here $\nu $ is the outward unit normal vector on $\partial\Omega$ with respect to $g_\nu$ and $i:\partial\Omega\hookrightarrow M$ is the inclusion map. For a locally Lipschitz function $v$ on $M$ and $a<b$, applying the anisotropic BV coarea formula \cite[Theorem~2.19]{FS} in local coordinates to $\min\{(v-a)_+,b-a\}$ yields
\beq \label{BV-coarea}
\int_a^b\mathcal P(\{v>t\})\,dt=\int_{\{a<v<b\}}F^*(x,-dv)\,d\mathfrak m.
\eeq
The following sharp isoperimetric inequality is due to D. Manini (\cite[Theorems 1.3--1.4]{Manini}).

\begin{prop} [\cite{Manini}] \label{prop24} Let $(M, F, \mathfrak m)$ be an $n\, (\geq 2)$--dimensional forward complete Finsler measure space satisfying {\bf Ric}$_N\geq 0$ for some $N \geq n$ and having Euclidean volume growth. Then,  for every bounded Borel subset $\Omega\subset M$, it holds the sharp isoperimetric inequality
\beq \mathcal P(\Omega)\geq N(\Theta\omega_N)^{1/N}m(\Omega)^{(N-1)/N}. \label{isop-ineq}\eeq

Further, if $\Lambda <\infty$ and $\partial M$ is locally forward convex, then, for a bounded Borel subset $\Omega\subset M$ with $m(\Omega)>0$ saturating (\ref{isop-ineq}), there exists (a unique) point $o\in M$ such that, up to a negligible set, $\Omega=B^+_r(o)$ with $r=\left(m(\Omega)/\Theta\omega_N\right)^{1/N}$. Moreover, the measure $\mathfrak m$ can be represented by the disintegration formula
\beqn \mathfrak m=\int_{\partial B^+_r(o)}\mathfrak m_\alpha\, \mathfrak q(d\alpha), \eeqn
where $\mathfrak q$ is a probability measure on $\partial B^+_r(o)$ and, for $\mathfrak q$-a.e. $\alpha$, $\mathfrak m_\alpha$ is concentrated on the unit-speed minimizing geodesic ray $\gamma_\alpha: [0,\infty)\to M$ from $\gamma_\alpha(0)=o$ through $\gamma_\alpha(r)=\alpha$. More precisely,
$ \mathfrak m_\alpha=(\gamma_\alpha)_\#\left(N\omega_N\Theta\,t^{N-1}\,dt\right),$  i.e., $\mathfrak m_\alpha$ can be identified (via the unit--speed parametrization of the ray) with $N\omega_N \Theta t^{N-1}\mathcal L^1((0, \infty))$.
\end{prop}

In Proposition \ref{prop24},
a negligible set can be understood as $m(\Omega\bigtriangleup B^+_r(o))=0$, where
$$\Omega\bigtriangleup B^+_r(o)= (\Omega\setminus B^+_r(o))\cup (B^+_r(o)\setminus \Omega). $$ In this paper, we always assume that $(M, F)$ is a Finsler manifold without boundary.  To better apply the isoperimetric inequality on $(M, F, \mathfrak m)$, we extend Proposition \ref{prop24} as below.

\begin{thm} \label{thm21} Let $(M, F, \mathfrak m)$ be as in Proposition \ref{prop24}. Then, for any Borel set $\Omega\subset M$ with $m(\Omega)<\infty$, we have \eqref{isop-ineq}.

Further, if $\Lambda <\infty$ and a Borel set $\Omega\subset M$ satisfies $0 < m(\Omega) < \infty$ and the equality in \eqref{isop-ineq},
then, for each fixed $x_0\in M$, there exists a number $r_0<\infty$ such that $m(\Omega\setminus B^+_{r_0}(x_0))=0$. In particular, $\Omega$ is a bounded Borel set up to a null measure set on $(M, F, m)$. \end{thm}

\begin{proof}  We first prove (\ref{isop-ineq}).  If $\mathcal{P}(\Omega)=+\infty$, there is nothing to prove. Otherwise, by Theorem B.5 in \cite{Manini}, there is a sequence \{$\Omega_j\}$ of compact sets such that
\beqn  m(\Omega_j\triangle \Omega)\to 0,  \qquad \mathcal P(\Omega)\ge\limsup_{j\to\infty}m^+(\Omega_j). \eeqn
Since each $\Omega_j$ is bounded,  we have $m^+(\Omega_j)\ge N(\Theta\omega_N)^{1/N} m(\Omega_j)^{(N-1)/N}$ from the proof of Theorem 1.3 in \cite{Manini}. Therefore,
\beqn  \mathcal P(\Omega) \ge\limsup_{j\to\infty} m^+(\Omega_j)\ge N(\Theta\omega_N)^{1/N}\limsup_{j\to\infty} m(\Omega_j)^{(N-1)/N}=N(\Theta\omega_N)^{1/N} m(\Omega)^{(N-1)/N}. \eeqn
Thus, \eqref{isop-ineq} follows.

Further, since $(M, F)$ is forward complete and $\Lambda<\infty$, every closed forward (i.e., backward) geodesic ball is compact and the sequence $\{B^+_t(x_0)\}$ exhausts $M$ for any fixed $x_0\in M$ by Hopf-Rinow's Theorem. Let $r(\cdot) =d_F(x_0, \cdot)$ the distance function from $x_0\in M$ and $ m_r(t): =m\bigl(\Omega\setminus B_t^+(x_0)\bigr)$. Since $m(\Omega)<\infty$, we have $\lim_{t\to \infty}m_r(t)=0.$  Applying Proposition \ref{prop24*} with $g={\bf 1}_{\Omega\cap\{r>t\}}$ yields $m_r(t)=\int_t^\infty\int_{\Omega\cap r^{-1}(s)\cap M_r}d\nu_s^+\,ds$. Consequently, for any $0<t_1<t_2$,
\begin{align*} m_r(t_1)- m_r(t_2)=& ~m\big(\Omega\cap \{t_1\leq r< t_2\}\cap M_r\big)
=\int_{t_1}^{t_2}\left(\int_{\Omega\cap r^{-1}(t)\cap M_r}\frac 1{F^*(x, dr)}d\nu_t^+\right)dt\nonumber \\=& ~ \int_{t_1}^{t_2}\left(\int_{\Omega\cap r^{-1}(t)\cap M_r} d\nu_t^+\right)dt < m(\Omega)< \infty.  \end{align*}  Thus $ m_r$ is locally absolutely continuous and
\beq  - m_r'(t)=\int_{\Omega\cap r^{-1}(t)\cap M_r}d\nu_t^+ \qquad {\rm{for\ a.e.}}\ t>0. \label{v-deriv} \eeq
 Now we prove that, for almost every $t>0$,
\beq   \mathcal P(\Omega\cap B_t^+(x_0))+\mathcal  P(\Omega\setminus B_t^+(x_0))  \leq \mathcal P(\Omega)+(1+\Lambda)(- m_r'(t)).  \label{eq-pt}\eeq
Fix a radius $t$ for which \eqref{v-deriv} holds and $m(\Omega\cap r^{-1}(t))=0$. For any $h>0$, define
\beqn  \eta_{t, h}(x):=\left\{ \begin{array} {lll}   1, &r(x)\leq t,\\
  (t+h-r(x))/h, &t<r(x)<t+h,\\
  0, &r(x)\geq t+h, \end{array} \right. \eeqn  and set $A_{t, h}: = \{x\in M\mid t<r(x)<t+h\}$.
Since $\Lambda<\infty$ and $F^*(dr)=1$ a.e. on $M$, the definition of the descending slope gives, a.e. on $A_{t, h}$,
\beqn & &|\partial\eta_{t, h}|=F^*(-d\eta_{t, h})=\frac{F^*(dr)}{h}\leq\frac 1h,\\ & & |\partial(1-\eta_{t, h})|=F^*(-d(1-\eta_{t, h}))=\frac{F^*(-dr)}{h}\leq\frac{\Lambda}{h}. \label{eta-R} \eeqn
 They vanish almost everywhere outside $A_{t,h}$. Since $m(\Omega)<\infty$, by Proposition B.4 in \cite{Manini}, there exist compactly supported Lipschitz functions $f_j: M\to [0, 1]$ such that
\beq   f_j\to\mathbf 1_\Omega\quad\text{in } L^1(M, \mathfrak m),  \qquad  \int_M|\partial f_j|\,dm\longrightarrow \mathcal P(\Omega). \label{f-j}\eeq
For a fixed $h>0$, set $v_j:=f_j\eta_{t, h}$ and $w_j:=f_j(1-\eta_{t, h})$. From the chain rule (\cite[Appendix A]{Manini}) and the triangle inequality, we obtain
\beqn
  |\partial v_j| \leq  \eta_{t, h}|\partial f_j| +f_j|\partial \eta_{t, h}|, \qquad  |\partial w_j|\leq (1-\eta_{t, h})|\partial f_j| +f_j|\partial (1-\eta_{t, h})|. \eeqn
 Therefore,
\beq  \int_M|\partial  v_j|\, d\mathfrak m +\int_M|\partial w_j|\,d\mathfrak m \leq\int_M|\partial f_j|\,d\mathfrak m  +\frac{1+\Lambda}{h}\int_{A_{t, h}}f_j\,d\mathfrak m. \label{d-vw}\eeq
  Choose a sequence $\{h_k\}$ such that $h_k\to 0$ as $k\to \infty$ and then choose $j_k\to\infty$ so that
 \beqn  |f_{j_k}-{\mathbf 1}_\Omega\|_{L^1(M, \mathfrak m)}=o(h_k),\qquad \int_M|\partial f_{j_k}|\,d\mathfrak m\longrightarrow \mathcal P(\Omega).\eeqn
This is possible by (\ref{f-j}). Let $v_{j_k}: =f_{j_k}\eta_{t,h_k}$ and $w_{j_k}:=f_{j_k}(1-\eta_{t, h_k}).$
 Since $m(\Omega\cap r^{-1}(t))=0$, we have
$$ v_{j_k}\longrightarrow {\mathbf 1}_{\Omega\cap B_t^+(x_0)},\qquad w_{j_k}\longrightarrow {\mathbf 1}_{\Omega\setminus B_t^+(x_0)} \quad\text{in }  L^1(M, \mathfrak m).$$
Moreover, since $ m(\Omega\cap A_{t, h})= m_r(t)- m_r(t+h)$ and $m(\Omega\cap A_{t, h_k})\to 0$ as $k\to \infty$,  we have
  \beqn \left|\frac 1{h_k}\int_{A_{t,h_k}}f_{j_k}\,d\mathfrak m  -\frac{m_r(t)-m_r(t+h_k)}{h_k}\right| &= & \left|\frac 1{h_k}\int_{A_{t,h_k}}f_{j_k}d\mathfrak m- \frac 1{h_k}\int_{A_{t, h_k}}{\mathbf 1}_\Omega d\mathfrak m\right|\nonumber \\
  &\leq & \frac{\|f_{j_k}-{\mathbf 1}_\Omega\|_{L^1(M, \mathfrak m)}}{h_k}\longrightarrow 0.\eeqn
   Moreover, $\frac{m_r(t)-m_r(t+h_k)}{h_k}$ tends to $ - m'_r(t)$ as $k\to \infty$ (cf. (\ref{v-deriv})). Applying  $(v_{j_k}, w_{j_k})$ to (\ref{d-vw}), and using the definition of relaxation of perimeter and the above $L^1$-convergence produce
 $$\begin{aligned}\mathcal P(\Omega\cap B_t^+(x_0))+\mathcal P(\Omega\setminus B_t^+(x_0)) &\leq \liminf_{k\to\infty}
  \left(\int_M|\partial v_{j_k}|\,dm+\int_M|\partial w_{j_k}|\,dm\right)\\&\leq P(\Omega)+(1+\Lambda)(-m_r'(t)). \end{aligned}$$
Thus \eqref{eq-pt} follows.
Note that $m(\Omega\setminus B_t^+(x_0))=m_r(t)$ and $m(\Omega\cap B_t^+(x_0))=m(\Omega)- m_r(t)$.  Plugging the equality of \eqref{isop-ineq} in (\ref{eq-pt}) yields
\beqn  C_N\left(m(\Omega)-m_r(t)\right)^k+C_N(m_r(t))^k  \leq C_N m(\Omega)^k +(1+\Lambda)(-m_r'(t)), \eeqn where $C_N:=N(\Theta\omega_N)^{1/N}$ and $k:=(N-1)/N$.
Thus, for almost every $t>0$,
\beq  - m_r'(t)\geq\frac{C_N}{1+\Lambda} \left(\big(m(\Omega)-  m_r(t)\big)^k+  m_r(t)^k-(m(\Omega))^k\right).  \label{V-deriv*}\eeq
Since $0<k<1$, $\lim_{s\to 0^+}\frac{(a-s)^k+s^k-a^k}{s^k}=1$, where $a=m(\Omega)>0$. There exists $\delta>0$ such that
\beq  (a-s)^k+s^k-a^k\geq\frac12 s^k,  \qquad\text{for\ } 0<s<\delta. \label{V-est}\eeq
Choose $t_0>0$ so large that $m_r(t)<\delta$ for any $t\geq t_0$. If $ m_r(t_0)=0$, the conclusion follows. Otherwise, suppose that $ m_r(t)>0$ for any finite $t\geq t_0$. Applying \eqref{V-est} to \eqref{V-deriv*} gives
\beqn  - m_r'(t)\geq\frac{C_N}{2(1+\Lambda)} m_r(t)^k  \qquad\text{for almost every } t\geq t_0. \eeqn
Let $w_r(t):= m_r(t)^{1-k}$. Since $m_r$ is locally absolutely continuous and positive, $w_r$ is absolutely continuous on each closed subinterval of $[t_0, \infty)$. The chain rule therefore gives
\beqn  w_r'(t)\leq-\frac{(1-k)C_N}{2(1+\Lambda)}  \qquad\text{for almost every } t\geq t_0. \eeqn
Integrating this inequality yields
\beqn  w_r(t)\leq w_r(t_0)  -\frac{(1-k)C_N}{2(1+\Lambda)}(t-t_0). \eeqn
The right-hand side is negative for a sufficiently large but finite $t$, which contradicts $w_r(t)> 0$. Thus $m_r(t)=0$ for some finite $t$, which shows that
$m(\Omega\setminus B^+_{r_0}(x_0))=0$ for some $r_0<\infty$.  \end{proof}

\section{Weighted Minkowski measure space} \label{sec3}

Let $(\mathbb R^n, H)$ be an $n$--dimensional Minkowski space and
\beqn  W^n_1:=\{x\in\mathbb{R}^n\mid H(x)<1\}\eeqn  be a unit Wulff ball in $(\mathbb R^n, H)$ with the Euclidean volume $\operatorname{Vol}(W^n_1)=\omega_n$, where $\omega_n:=\pi^{n/2}/\Gamma(1+n/2)=\operatorname{Vol}(\mathbb B^n_1)$, the volume of the unit ball $\mathbb B^n_1$ in $\mathbb R^n$. Thus the Busemann--Hausdorff measure $\mathfrak m_{BH}$ on $(\mathbb R^n, H)$ is just the Euclidean Lebesgue measure with $d\mathfrak m_{BH}=dx$. Denote by $\mathcal W^{n-1}: =\{x\in\mathbb{R}^{n}\mid H(x)=1\}=\partial W^n_1$, which is a closed and smooth convex hypersurface in $(\mathbb R^n, H)$, called the {\it Wulff shape}.

The dual  norm $H^*:\mathbb{R}^n\to[0,\infty)$ of $H$ is defined by $$H^*(\xi):=\sup_{y\in \mathcal W^{n-1}}\langle \xi,y\rangle,  \qquad \xi\in\mathbb{R}^n. $$ Then $H^*$ is a Minkowski norm in $\mathbb R^n$ with $H^*(dH(y))=1$ and $H(dH^*(\xi))=1$ (\cite[Lemma 3.1]{CS}).
 Fix $N\in [n, \infty)$, we define a measure $\mu$ on $(\mathbb{R}^n, H)$ determined by
\beq
d\mu_{H, N}:=\varsigma(x)\, d\mathfrak m_{BH}=\varsigma(x)\,dx, \ \ \ \ \
\varsigma(x):=\frac{\omega_N}{A_H} H(x)^{N-n},  \label{mu-HN}\eeq
where $\omega_N$ is the same as in (\ref{AVR}) and
$A_H:=\int_{W^n_1} H(x)^{N-n}\, dx$.
Since $H$ is positive and smooth on $W^n_1\setminus\{0\}$, we have $0<A_H<\infty$. Note that $\omega_N$ is not necessarily the volume of a unit Euclidean ball unless $N\in \mathbb N$. In the case when $N=n$, $A_H=\operatorname{Vol}( W^n_1)=\omega_n$ and hence $d\mu_{H, n}=dx$. Otherwise, $N > n$ and $\varsigma\geq 0$. In this case, $\varsigma$ is smooth on $\mathbb R^n\setminus\{0\}$ and $x=0$ is an isolated zero of $\varsigma$. From (\ref{mu-HN}), we can see that the measure $\mu$ is absolutely continuous with respect to the Lebesgue measure $\mathcal L^n$($dx$). Thus $\mu$ is a positive Borel measure in $\mathbb R^n$ with a nonnegative density function $\varsigma$. Note that $\mu$ can be regarded as the {\it weighted Lebesgue measure} with weight $\varsigma$. we call the triple $(\mathbb R^n, H, \mu)$ a {\it weighted Minkowski measure space}.  Denote $\mu(B)=\int_B d\mu_{H, N}$, the measure of a Borel set $B\subset\mathbb{R}^n$ with respect to $\mu$.

\begin{lem}\label{lem31}
For any $r>0$, let $W^n_r:=\{x\in\mathbb{R}^n :  H(x)<r\}$ be the Wulff ball of radius $r$ in $(\mathbb R^n, H)$. Then $\mu\left(W^n_r\right)=\omega_Nr^N$.
\end{lem}

\begin{proof}
By the change of variables $x=rz$, where $z\in W_1^n$, we have $dx=r^n dz$. From the homogeneity of $H$, one obtains
\beqn
\mu\left(W_r^n\right)= \frac{\omega_N}{A_H}\int_{W_r^n} H(x)^{N-n}\,dx= \frac{\omega_N}{A_H}\int_{W_1^n} (r H(z))^{N-n}r^n\,dz= \omega_N r^N.\eeqn\end{proof}

To define the  perimeter of the Wulff shape $\mathcal W_r^{n-1}: =\partial W_r^n$ for any $r>0$, we define a vector $\nu_H$ at any $x\in \mathcal W_r^{n-1}$ in the Minkowski space $(\mathbb R^n, H)$ by
\beq \nu_H:=dH^*({\bf n})=(H^*_{{\mathbf n}^1}, \ldots, H^*_{{\bf n}^n})({\bf n}),\label{aniso-normal}\eeq  where ${\bf n}=({\bf n}^1, \ldots, {\bf n}^n)$ is the Euclidean outer normal vector field on $\mathcal W_r^{n-1}$ in $\mathbb R^n$ and $H^*_{{\bf n}^i}$ mean the partial derivatives of $H^*(\bf n)$ with respect to ${\bf n}^i$. Then $H(\nu_H)=H(dH^*({\mathbf n}))=1$. We call $\nu_H$ the {\it unit anisotropic outer normal vector} at $x\in \mathcal W_r^{n-1}$ in $(\mathbb R^n, H)$.

Given  the standard Lebesgue volume form $dx$ on $\mathbb R^n$,  the induced area measure on the hypersurface $\mathcal W_r^{n-1}$ with respect to $\nu_H$ is determined by $d\sigma_H=\nu_H\rfloor dx$. We can write $\nu_H\in \mathbb R^n$ as the tangent part and the normal part in $\xi$ with respect to the Euclidean inner product. By a direct calculation, we have \beq d\sigma_H=H^*({\bf n})dA, \label{area measure}\eeq
where $dA$ is the Euclidean area measure on $\mathcal W_r^{n-1}$. The corresponding area measure $\sigma_H$ is said to be the {\it anisotropic area measure} on $\mathcal W_r^{n-1}$.  With respect to the weighted Lebesgue measure $\mu$ on $(\mathbb R^n, H)$ with the density function $\varsigma$, the Hausdorff measure $\sigma_{H, N}$ on $\mathcal W_r^{n-1}$ is determined by
\beq d\sigma_{H, N}=\varsigma(x)d\sigma_H=\varsigma(x)H^*({\bf n})dA, \label{aniso-area}\eeq which is the one induced by $d\mu_{H, N}$.  The measure $\sigma_{H, N}$ is said to be the {\it weighted anisotropic measure} on $\mathcal W_r^{n-1}$. With this, we define the {\it weighted anisotropic perimeter} of $ W_r^{n}$  by
\beqn \mathcal{P}_{H, N}(W_r^{n}):= \int_{\mathcal W_r^{n-1}}d\sigma_{H, N}= \int_{\mathcal W_r^{n-1}} \varsigma(x) H^*({\bf n}(x)) dA. \eeqn

\begin{prop}\label{prop31}
For any $r>0$, we have $\mathcal{P}_{H, N}\bigl(W_r^{n}\bigr)=N\omega_Nr^{N-1}$. Hence
\beq\label{sharp-isop-ineq-Rn}
\mathcal{P}_{H, N}( W_r^{n})= N \omega_N^{1/N} \mu\left(W^n_r\right)^{(N-1)/N}.
\eeq
\end{prop}

\begin{proof}
By Lemma~\ref{lem31}, we have $\mu\left(W^n_r\right)=\omega_Nr^N$. It suffices to prove $\mathcal{P}_{H, N}\bigl( W_r^{n}\bigr)=N\omega_Nr^{N-1}$.
To avoid the singularity of $H$ at the origin, we choose $0 < \delta < r$ and consider the annulus $A_\delta := \{x \in \mathbb{R}^n : \delta < H(x) < r\}$. Then $H$ is smooth and $dH \neq 0$ on $A_\delta$, and its level sets are compact smooth hypersurfaces. Applying \eqref{coarea} to $u = H\in C^\infty(A_{\delta})$ with $f\equiv1$ on $A_\delta$ yields
\beqn
\mu(A_\delta) = \int_{A_\delta} \, d\mu_{H, N} = \int_\delta^r \left( \int_{\mathcal W_t^{n-1}} \, \varsigma(x)H^*({\bf n}(x)) dA\right) dt=\int_\delta^r \mathcal{P}_{H, N}(W_t^{n}) \, dt,
\eeqn where we used $H^*(dH(x))=1$.
From this and Lemma \ref{lem31}, one obtains
\beqn
\omega_N r^N - \omega_N \delta^N = \int_\delta^r \mathcal{P}_{H, N}(W_t^{n}) \, dt.
\eeqn
Letting $\delta \to 0^+$ yields
\beq
\omega_N r^N = \int_0^r \mathcal{P}_{H, N}(W_t^{n}) \, dt. \label{integral}
\eeq

For any $t > 0$ and $x\in W_t^n$, let $x = tz$ with $z \in W_1^n$. Then $dA_x = t^{n-1} dA_z$ and $\varsigma(tz) = t^{N-n} \varsigma(z)$. Since ${\bf n}(x)$ is invariant up to a scaling of $x$, i.e., ${\bf n}(tz) = {\bf n}(z)$, we have
\beqn
\mathcal{P}_{H, N}( W_t^{n}) &=&\int_{\mathcal W^{n-1}} \varsigma(tz) H^*({\bf n}(z)) t^{n-1} dA_z \\
&=& t^{N-1} \int_{\mathcal W_1^{n-1}} \varsigma(z) H^*({\bf n}(z)) dA_z = t^{N-1} \mathcal{P}_{H, N}( W_1^{n}).\eeqn
Plugging this in \eqref{integral} gives
\beqn
\omega_N r^N = \mathcal{P}_{H, N}( W_1^{n}) \int_0^r t^{N-1} dt = \frac{1}{N}r^N \mathcal{P}_{H, N}(W_1^{n}),
\eeqn
namely, $\mathcal{P}_{H, N}( W_1^{n}) = N\omega_N$. By scaling as before, we conclude that $\mathcal{P}_{H, N}(W_r^{n}) = N\omega_N r^{N-1}$. This completes the proof.
\end{proof}

To establish the Sobolev inequality on $(\mathbb R^n, H, \mu)$ for $H$-radial functions $u=f\circ H$, we need Horiuchi's result for weighted Sobolev inequalities with homogeneous weights (\cite{Hor}). For $1<p<\infty$ and $\alpha>-n/p$, let $L^p_\alpha(\mathbb R^n)$ denote the space of Lebesgue measurable functions with
$\|u\|_{L^p_\alpha(\mathbb R^n)}^p:=\int_{\mathbb R^n}|u|^p|x|^{p\alpha}\,dx<\infty$. For the parameters in Lemma \ref{lem32} below, define the weighted Sobolev space $W^{1, p}_{\alpha,\beta}(\mathbb{R}^n)=\overline{C_0^\infty(\mathbb{R}^n)}$ with respect to the weighted Sobolev norm $$\|u\|_{W^{1,p}_{\alpha,\beta}(\mathbb{R}^n)}:=\|u\|_{L^{q}_\beta(\mathbb{R}^n)}+\|\nabla u\|_{L^p_\alpha(\mathbb{R}^n)}, $$ and its radial subspace $R^{1,p}_{\alpha,\beta}(\mathbb{R}^n)$ as the closure of the smooth compactly supported radial functions with respect to $\|\cdot \|_{W^{1,p}_{\alpha,\beta}(\mathbb{R}^n)}$.
The gradient in these weighted completions is the weighted limit of gradients, which agrees with the ordinary weak gradient on compact subsets of $\mathbb R^n\setminus\{0\}$.

\begin{lem}[\cite{Hor}]\label{lem32}
Let $n \ge 2$, $1 < p < \infty$, and let $q, \alpha, \beta$ satisfy
\beqn
0< \frac{1}{p} - \frac{1}{q} = \frac{1 - \alpha + \beta}{n},\qquad (1 - \alpha + \beta)p < n,\qquad -\frac{n}{q} < \beta\leq \alpha.
\eeqn
Then, for any radial function $u:=u(|x|)$ in $R^{1, p}_{\alpha,\beta}(\mathbb{R}^n)$, there is a sharp constant $C:=S_R^{-1/p}>0$ such that
\beq \label{Eucl-Sob-ineq}
\left( \int_{\mathbb{R}^n} |u|^q |x|^{q\beta} dx \right)^{1/q}\le C\left( \int_{\mathbb{R}^n} |\nabla u|^p |x|^{p\alpha} dx \right)^{1/p}, \eeq
 where $\zeta := 1 - \alpha + \beta$ and
 \beq\label{S-R} S_R := \pi^{\frac{p\zeta}{2}} n \left(\frac{n - \zeta p}{p-1}\right)^{p-1}\left(\frac{n-p+p\alpha}{n-\zeta p}\right)^{p-\frac{p\zeta}{n}}
\left(\frac{2(p-1)}{\zeta p}\right)^{\frac{p\zeta}{n}} \, \left[\frac{\Gamma(n/\zeta p)\,\Gamma(n(p-1)/\zeta p)}{\Gamma(n/2)\,\Gamma(n/\zeta)}\right]^{\frac{p\zeta}{n}}.\eeq
For a nonzero radial function $u\in\mathcal R_{\alpha,\beta}^{1,p}(\mathbb R^n)$, the equality holds in \eqref{Eucl-Sob-ineq} if and only if $u$ is given by $u(x) := \pm \Bigl(a+b\,|x|^{\frac{hp}{p-1}}\Bigr)^{1-\frac{n}{p\zeta}}$, where $h := \frac{\zeta\,(n-p+p\alpha)}{n-p\,\zeta},$ and $a,\,b$ are positive constants.\end{lem}

The inequality and sharp constant on smooth radial functions in Lemma \ref{lem32} are given by \cite[Lemma 3.1]{Hor} and pass to the completion. On each compact annulus the weights are bounded above and below by positive constants. Thus the function $f$ of a radial representative $u(x)=f(|x|)$ in this completion is locally absolutely continuous. Based on this, we shall prove the Sobolev inequality on $(\mathbb R^n, H, \mu)$ for any $H$-radial functions $u\in \dot{W}^{1,p}(\mathbb{R}^n, \mu)$. For this, we need the following formula.

\begin{lem} \label{lem33} For any nonnegative measurable function $g: [0,+\infty)\to [0,+\infty]$, we have
\beq \label{g-H}
\int_{\mathbb{R}^n} g\left(H(x)\right) d\mu_{H, N} = N\omega_N \int_0^\infty g(t) t^{N-1} dt, \eeq
where both sides may take the value $+\infty$.
\end{lem}

\begin{proof} By definition, we have
\beqn \int_{\mathbb{R}^n} g\left(H(x)\right) d\mu_{H, N} = \frac{\omega_N}{A_H} \int_0^\infty g(t) t^{N-1} dt \int_{\mathcal W^{n-1}} d\sigma_H,\eeqn where $d\sigma_H$ is given by \eqref{area measure}.
Recall that \(A_H = \int_{W_1^n} H(x)^{N-n} dx\) and $H^*(dH)=1$. By Remark \ref{rem21}, applying the coarea formula to \(A_H\) in the polar coordinates yields
\beqn A_H = \int_0^1 \int_{\mathcal W^{n-1}} t^{N-n} \cdot t^{n-1} dt \, d\sigma_H = \frac{1}{N} \int_{\mathcal W^{n-1}} d\sigma_H.\eeqn
Inserting this back yields \eqref{g-H}. \end{proof}

Let $AC_{\mathrm{loc}}(I)$ be the set of locally absolutely continuous functions on $I\subset \mathbb R$. For any $f\in AC_{\mathrm{loc}}(I)$, $f$ is differentiable a.e. on $I$ and $f'\in L^1_{\rm{loc}}(I)$.

\begin{lem} \label{lem34} Let \((\mathbb{R}^n, H, \mu)\) be a weighted Minkowski space. If $H$ is absolutely homogeneous and  $u(x)=f(H(x))\in \dot W^{1, p}(\mathbb R^n\setminus\{0\}, \mu)$, then  $f\in AC_{\mathrm{loc}}((0,\infty))$ satisfying
  \beq \int_0^\infty\left(|f(t)|^{p_N^*}+ |f'(t)|^p\right)t^{N-1}dt <\infty.\label{ff}\eeq \end{lem}
\begin{proof} Since $u\in \dot W^{1, p}(\mathbb R^n\setminus\{0\}, \mu)$, we have $u\in L^p(K, \mu)$ by H\"older inequality for any relatively compact subset $K\Subset \mathbb R^n\setminus\{0\}$, and hence $u\in W^{1, p}_{\rm{loc}}(\mathbb R^n\setminus\{0\})$.
 Note that $u(x)=f(H(x))$ for any $x\in \mathbb R^{n}$. In the local polar coordinates $(t, y)$, $\mathbb R^n=(0, \infty)\times \mathcal W^{n-1}$ and $u(ty)=f(H(ty))=f(t)$ for a.e. $x=ty\in \mathbb R^n\setminus\{0\}$. Thus $f\in W^{1, p}_{\rm{loc}}((0, \infty))$, which implies that $f\in AC_{\rm{loc}}((0, \infty))$. Therefore $f$ is differentiable a.e. on $(0, \infty)$ and $du=f'(H(x))dH(x)$ a.e. on $\mathbb R^n\setminus\{0\}$.
  Applying \eqref{g-H} with \(g(t) = |f(t)|^{p_N^*}\) and \(g(t) = |f'(t)|^p\) respectively,  and using the chain rule with $H^*(dH) = 1$, we obtain
\beq & \int_{\mathbb{R}^n} |u|^{p_N^*} d\mu_{H, N} = N\omega_N \int_0^\infty |f(t)|^{p_N^*} t^{N-1} dt<\infty, \label{eq-1} \\
 & \int_{\mathbb{R}^n} H^{*p}(du) d\mu_{H, N} = N\omega_N \int_0^\infty |f'(t)|^p t^{N-1} dt<\infty, \label{eq-2} \eeq where we used the absolute homogeneity of $H$ in (\ref{eq-2}). Hence (\ref{ff}) follows.
\end{proof}

\begin{prop}\label{prop32}
Let \((\mathbb{R}^n, H, \mu)\) be an $n\, (\geq 2)$--dimensional weighted Minkowski space. If $H$ is absolutely homogeneous, then, for any  \(1 < p < N\), where $N\in [n, \infty)$, and any $H$--radial function $u(x)=f(H(x))$ for $x\in \mathbb R^n\setminus\{0\}$, where $f\in AC_{\mathrm{loc}}((0,\infty))$ satisfying (\ref{ff}),
 it holds
\beq \label{4.1}
\left(\int_{\mathbb{R}^n} |u|^{p_N^*} d\mu_{H, N} \right)^{1/p_N^*} \le \mathrm{AT}(N,p) \left(\int_{\mathbb{R}^n} H^*(du)^p d\mu_{H, N}\right)^{1/p},
\eeq
where $p_N^*= Np/(N-p)$ and $\mathrm{AT}(N, p)$ is given by \eqref{AT} in which $n$ is replaced by $N$.
Moreover, the constant \(\mathrm{AT}(N, p)\) is sharp,  and the equality holds in \eqref{4.1} for a nonzero $H$-radial function $u$ if and only if
\beq  u(x) =\pm \left(a + b H(x)^{p'}\right)^{\frac{p-N}{p}},\label{u(x)} \qquad \text{a.e. on }\ \mathbb R^n, \eeq  where $a$ and $b$ are positive constants. \end{prop}

\begin{proof} Let $\tilde u(x) := f(|x|)$ for $x\in \mathbb R^n\setminus\{0\}$. Since $f\in AC_{\rm{loc}}((0, \infty))$ satisfying (\ref{ff}), $\tilde u\in W_{\mathrm{loc}}^{1,p}(\mathbb R^n\setminus\{0\})$ with $d\widetilde u(x)=f'(|x|){x}/{|x|}$ a.e. on $\mathbb R^n\setminus\{0\}$.  In the Euclidean polar coordinates $(s, \theta_E)$, $dx = s^{n-1} ds\wedge d\theta_E$ with $\int_{S^{n-1}} d\theta_E = n\omega_n$, where $s:= |x|$. Put
$$q:=p_N^*, \qquad \alpha:=(N-n)/p, \qquad \beta:=(N-n)/q.$$  By (\ref{ff}) and the Euclidean polar coordinate formula, we obtain
\beq
\int_{\mathbb R^n}|\widetilde u|^q|x|^{q\beta}\,dx
=n\omega_n\int_0^\infty |f(s)|^{p_N^*} s^{N-1}\,ds<\infty,
\label{eq-3}
\eeq
and
\beq
\int_{\mathbb R^n}|\nabla \widetilde u|^p|x|^{p\alpha}\,dx
=n\omega_n\int_0^\infty |f'(s)|^p s^{N-1}\,ds<\infty,
\label{eq-4}\eeq
where we used $q\beta=p\alpha=N-n$ and $|\nabla \widetilde u|$ means the Euclidean norm of the gradient $\nabla \tilde u$ in $\mathbb R^n$.
 We next verify that $\widetilde u$ belongs to the weighted radial space $R_{\alpha,\beta}^{1,p}(\mathbb R^n)$ defined above.

Choose smooth cut-off functions $\chi_\varepsilon,\eta_R$ on $[0,\infty)$ such that
\beqn \begin{gathered}\chi_\varepsilon=0\text{ on }[0,\varepsilon],\quad\chi_\varepsilon=1\text{ on }[2\varepsilon,\infty),\quad
|\chi_\varepsilon'|\le C\varepsilon^{-1},\\\eta_R=1\text{ on }[0,R],\quad\eta_R=0\text{ on }[2R,\infty),\quad|\eta_R'|\le CR^{-1}.
\end{gathered}
\eeqn
For $0<2\varepsilon<R$, set
\beqn f_{\varepsilon,R}(s):=\chi_\varepsilon(s)\eta_R(s)f(s), \qquad \widetilde u_{\varepsilon,R}(x):=f_{\varepsilon,R}(|x|).\eeqn
For fixed $\varepsilon,R$, $f_{\varepsilon,R}$ is absolutely continuous and supported in a compact subinterval of $(0,\infty)$ since $f\in AC_{\mathrm{loc}}((0,\infty))$. By one-dimensional smooth approximation on this interval, $\widetilde u_{\varepsilon,R}$ can be approximated in the weighted norm by smooth compactly supported radial functions on $\mathbb R^n$.

The convergence of the function terms and of the terms involving $f'$ follows from (\ref{ff}). In fact, by definition of $\chi_\varepsilon$ and $\eta_R$, we write $\int_0^\infty |f'_{\varepsilon, R}(s)|^p s^{N-1}ds=\int_\varepsilon^{2\varepsilon}+\int_{2\varepsilon}^R+\int_R^{2R}.$
 Since $N(1-p/q)=p$, by H\"older's inequality,
 \beqn \int_\varepsilon^{2\varepsilon} |f(s)|^p|\chi_\varepsilon'(s)|^p s^{N-1}\,ds &\leq & \frac C{\varepsilon^p}
\left(\int_\varepsilon^{2\varepsilon}|f(s)|^qs^{N-1}\,ds\right)^{p/q} \, \cdot \left(\int_\varepsilon^{2\varepsilon}
s^{N-1}\,ds\right)^{1-p/q} \\ &\leq & C\left(\int_\varepsilon^{2\varepsilon} |f(s)|^qs^{N-1}\,ds\right)^{p/q} \longrightarrow 0\ (\varepsilon\rightarrow  0).\eeqn
In the same way, $\int_R^{2R} |f(s)|^p|\eta_R'(s)|^p s^{N-1}\,ds\rightarrow 0$ as $R\rightarrow \infty$.
Thus, by smoothing on the annuli and taking a diagonal sequence, we obtain smooth compactly supported radial functions converging to $\widetilde u$ in $L^q_\beta$, with gradients converging to $f'(|x|)x/|x|$ in $L^p_\alpha$. This identifies $\widetilde u$ with an element of $R_{\alpha,\beta}^{1,p}(\mathbb R^n)$ in the weighted completion.

On the other hand, for the function $u(x)=f(H(x))$, we have \eqref{eq-1}--\eqref{eq-2} from the proof of Lemma \ref{lem34}.  Observe that the integral on RHS of \eqref{eq-1} is equal to that of \eqref{eq-3}  and the integral on RHS of \eqref{eq-2} is equal to that of \eqref{eq-4}. Thus we obtain
\beq & \int_{\mathbb{R}^n} |u|^{p_N^*} d\mu_{H, N} = \frac{N\omega_N}{n\omega_n} \int_{\mathbb{R}^n} |\tilde u|^{p_N^*} |x|^{N-n} dx,\label{4.3}
\\
& \int_{\mathbb{R}^n} H^{*p}(du) d\mu_{H, N} = \frac{N\omega_N}{n\omega_n} \int_{\mathbb{R}^n} |\nabla \tilde u|^p |x|^{N-n} dx.\label{4.4} \eeq
 Since
\beqn  p\alpha=q\beta=N-n, \qquad  \frac1p-\frac1q=\frac1N=\frac{\zeta}{n}, \qquad \zeta p=\frac{np}{N}<n, \qquad -\frac nq<\beta\leq\alpha,\eeqn
 all the assumptions of Lemma \ref{lem32} are satisfied. Applying Lemma \ref{lem32} with $\zeta=1-\alpha+\beta=n/N$ to $\widetilde u$ gives
\beq \label{w-sob-ineq-Rn}
\left(\int_{\mathbb{R}^n} |\tilde u|^{p_N^*} |x|^{N-n} dx\right)^{1/p_N^*} \le S_R^{-1/p} \left(\int_{\mathbb{R}^n} |\nabla \tilde u|^p |x|^{N-n} dx\right)^{1/p}. \eeq
 Plugging $\zeta=n/N$, $\alpha=(N-n)/p$, and $\beta=(N-n)/q$ in (\ref{S-R}) yields
\beq \label{4.6} S_R^{- 1/p} = \mathrm{AT}(N, p) \left(\frac{N\omega_N}{n\omega_n}\right)^{1/N}. \eeq
Thus, \eqref{4.1} follows from \eqref{4.3}--\eqref{4.6} and $\frac 1{p}-\frac 1{p_N^*}=\frac 1N$.

Next, we prove the sharpness. Consider the Wulff--Talenti bubbles
\beqn u_\lambda(x) = \pm \left(\lambda + H(x)^{p'}\right)^{\frac{p-N}{p}}, \qquad \lambda > 0, \eeqn and
write \(u_\lambda(x) = f_\lambda(t)=\pm \left(\lambda + t^{p'}\right)^{\frac{p-N}{p}}\) with \(t = H(x)\). Obviously, $f_\lambda$ is a $C^1$ function. Now we check that $f_\lambda$ satisfies (\ref{ff}). In fact, since $p_N^*(p-N)/{p} = -N$ and $p(p'-1) = p'$, we have
\beqn  \int_0^\infty|f_\lambda(t)|^{p_N^*}t^{N-1}dt &=& \int_0^\infty (\lambda + t^{p'})^{-N} t^{N-1} \, dt, \\
 \int_0^\infty|f'_\lambda(t)|^pt^{N-1}dt &=& \left(\frac{N-p}{p-1}\right)^p \int_0^\infty t^{N+p'-1} (\lambda + t^{p'})^{-N} dt. \eeqn
Let $z = t^{p'}/\lambda$. Then \(t^{N-1} dt = \frac{1}{p'} \lambda^{N/p'} z^{N/p' - 1} dz\) and \((\lambda + t^{p'})^{-N} = \lambda^{-N} (1 + z)^{-N}\). Therefore,
\beqn
 \int_0^\infty|f_\lambda(t)|^{p_N^*}t^{N-1}dt =\frac{1}{p'} \lambda^{N/p' - N}\int_0^\infty z^{N/p' - 1} (1+z)^{-N} dz
=\frac{1}{p'} \lambda^{-N/p} B\left(\frac{N}{p'}, \frac{N}{p}\right)<\infty,\eeqn and
\beqn \int_0^\infty|f_\lambda'(t)|^pt^{N-1}dt &=&\frac {1}{p'} \left(\frac{N-p}{p-1}\right)^p  \lambda^{1 - N/p} \int_0^\infty z^{N/p' } (1 + z)^{-N} dz \nonumber \\
&=& \frac{1}{p'} \left( \frac{N-p}{p-1} \right)^p \lambda^{1 - N/p}B\left( \frac{N}{p'} + 1, \frac{N}{p} - 1 \right)<\infty, \eeqn
where $B$ is the Beta function given by $B(a, b) = \int_0^\infty s^{a-1}(1+s)^{-a-b} ds$ for $a, b>0$. Thus $f_\lambda$ satisfies (\ref{ff}).
Applying  \eqref{g-H} with $g(t)=|f_\lambda(t)|^{p_N^*}$ and $g(t)=|f_\lambda'(t)|^p$ respectively gives
\beq \int_{\mathbb{R}^n} |u_\lambda|^{p_N^*} \, d\mu_{H, N} = N\omega_N \int_0^\infty|f_\lambda(t)|^{p_N^*}t^{N-1}dt=\frac{N\omega_N}{p'} \lambda^{-N/p} B\left(\frac{N}{p'}, \frac{N}{p}\right),\label{u-lambda-p} \eeq
and
\beq
\int_{\mathbb{R}^n} H^{*p}(du_\lambda) d\mu_{H, N} &=& N\omega_N\int_0^\infty|f_\lambda'(t)|^pt^{N-1}dt \nonumber\\
&=& \frac{ N \omega_N}{p'} \left( \frac{N-p}{p-1} \right)^p \lambda^{1 - N/p}B\left( \frac{N}{p'} + 1, \frac{N}{p} - 1 \right),\label{du-lambda-p} \eeq
where we used the absolute homogeneity of $H^*$, which is from the absolute homogeneity of $H$. Using $B(a+1, b-1) = \frac{a}{b-1} B(a, b)$ with  $a = N/p'$ and $b = N/p$, one obtains
\beqn
B\left(\frac{N}{p'} + 1, \frac{N}{p} - 1\right) = \frac{N(p-1)}{N-p} B\left(\frac{N}{p'}, \frac{N}{p}\right). \eeqn Hence
\beq \int_{\mathbb{R}^n} H^{*p}(du_\lambda) d\mu_{H, N}= \frac{ N^2 \omega_N}{p'} \left( \frac{N-p}{p-1} \right)^{p-1} \lambda^{1 - N/p}B\left(\frac{N}{p'}, \frac{N}{p}\right).\label{du-lambda-pB}\eeq
It follows from \eqref{u-lambda-p},  \eqref{du-lambda-pB} and $1/p- 1/p_N^* = 1/N$ that
\beqn Q_\lambda : = \frac{\left(\int_{\mathbb R^n} H^{*p}(du_\lambda) d\mu_{H, N}\right)^{1/p}}{\left(\int_{\mathbb R^n} |u_\lambda|^{p_N^*} d\mu_{H, N}\right)^{1/p_N^*}}=  N^{1/p} \, (p')^{-1/N}\, (N\omega_N)^{1/N}\,\left(\frac{N-p}{p-1}\right)^{1/p'} B\left(\frac N{p'}, \frac Np\right)^{1/N}, \eeqn in which the powers of \(\lambda\) cancel since $-\frac{N}{p p_N^*} = \frac{1}{p} - \frac{N}{p^2}$.
Note that \beqn \omega_N = \frac{\pi^{N/2}}{\Gamma(1 + N/2)}, \ \ \ \  B\left(\frac N{p'}, \frac Np\right) = \frac{\Gamma(N/p')\Gamma(N/p)}{\Gamma(N)}.\eeqn  Then
\beqn Q_\lambda^{-1} = \pi^{-1/2} N^{-1/p} \left(\frac{p-1}{N-p}\right)^{1/p'} \left[ \frac{\Gamma(1 + N/2)\Gamma(N)}{\Gamma(N/p)\Gamma(1 + N/p')} \right]^{1/N} = \mathrm{AT}(N, p).\eeqn Therefore the constant in \eqref{4.1} is sharp, and equality is attained by the functions $u_\lambda$.

Conversely, let $u(x) = f(H(x))\neq 0$ be an $H$-radial function attaining the equality in \eqref{4.1}.  By \eqref{4.3}, \eqref{4.4} and \eqref{4.6}, the equality holds in \eqref{4.1} if and only if  the equality holds in \eqref{w-sob-ineq-Rn} for the radial function \(\tilde u(x) = f(|x|)\). By Lemma \ref{lem32}, we obtain
\beqn \tilde u(x) = \pm \left(a + b |x|^{hp'}\right)^{1-\frac{n}{p\zeta}}, \qquad \ \  h=\frac{\zeta(n-p+p\alpha)}{n-p\zeta}, \quad a, b > 0,. \eeqn
For the above choices of $\alpha$ and $\zeta$, we have $\zeta=n/N$, $n-p+p\alpha=N-p$ and $n-p\zeta=n(N-p)/N$. Thus $h=1$ and $1- n/{p\zeta}=(p-N)/p$. Consequently, $$ \tilde u(x) =\pm\left(a + b |x|^{p'}\right)^{\frac{p-N}p},$$ equivalently, $\tilde u=f(|x|)$, where $f(t) =\pm (a + bt^{p'})^{\frac{p-N}{p}}$. Hence $u(x) = f(H(x))$ gives \eqref{u(x)}.  \end{proof}

Combining Lemma \ref{lem34} with Proposition \ref{prop32} gives the following result.
\begin{thm} \label{thm31}  Let \((\mathbb{R}^n, H, \mu)\) be as in Proposition \ref{prop32}. Then (\ref{4.1}) holds for any  $1 < p < N$ and any $H$--radial function $u(x)=f(H(x))\in \dot W^{1, p}(\mathbb R^n\setminus\{0\})$, where $N\in [n, \infty)$.
Moreover, the constant \(\mathrm{AT}(N, p)\) is sharp,  and the equality holds in \eqref{4.1} for a nonzero $H$-radial function $u$ if and only if $u$ is given by (\ref{u(x)}).\end{thm}


\section{Anisotropic symmetrization}\label{sec:rearrange}

 Let $(M, F, \mathfrak m)$ be an $n$--dimensional Finsler measure space,  and let $(\mathbb R^n, H, \mu$) be the weighted Minkowski measure space introduced in Section 4. For any domain $\Omega\subset M$ with $m(\Omega)<\infty$, set $$\Omega^*: =W_r^n\subset \mathbb{R}^n,$$ where $W_r^n$ is the Wulff ball of radius  $r:=\left(m(\Omega)/\omega_N\right)^{1/N}$. We set $W_0^n=\emptyset$. It is easy to see that $m(\Omega)=\mu(\Omega^*)$ by Lemma~\ref{lem31}. In this case, we call $\Omega^*$ the {\it anisotropic rearrangement} of $\Omega$ with respect to $H$.

Now let $u$ be a measurable function on $(M, F, \mathfrak m)$. For such a function, we consider the Schwarz symmetrization (or rearrangement) in Finsler geometry,  inspired from the classical works in \cite{Aubin} and \cite{Ta}, and the work in  \cite{BK} in Riemannian setting etc.. For a more general treatment, we refer to \cite[Chapter 1] {Ke}) and \cite[Chapter 3]{LL}.  In this spirit, we shall define an $H$--radial function $u^*: \Omega^*\to [0, \infty)$ in $(\mathbb R^n, H, \mu)$ such that $u^*$ is  nonincreasing in $H(x)$, $\|u\|_{L^p(\Omega, \mathfrak m)}=\|u^*\|_{L^p(\Omega^*, \mu)}$ for $p>1$,  and the superlevel sets of $u$ and $u^*$ preserve the same measures, i.e.,  $ m\left(\{ x\in \Omega\mid |u(x)|>t\}\right)=\mu\left(\{ x\in \Omega^*\mid u^*(x)>t\}\right)$ for any $t>0$. In this case, $u^*$ is said to be the {\it anisotropic rearrangement function} of $u$ with respect to $H$.

For any $t>0$, let
$$ \mathfrak M_u(t):=m\big(\left\{x\in \Omega\mid |u(x)|>t\right\}\big), $$ which is the measure of the set $\{|u|>t\}$ with respect to $\mathfrak m$.
Obviously, $\mathfrak M_u(t)=0$ for all $t>\operatorname{ess\, \sup}_\Omega (|u|)$ and $\mathfrak M_u(t)=m(\Omega)$ for $t<\operatorname{ess\, \inf}_\Omega (|u|)$. Moreover, $\mathfrak M_u(t)$ is non--increasing in $t$.
With this, we further define a function $u^\sharp:[0, +\infty)\to [0,\infty]$ by
\beq
u^\sharp(s):=\left\{\begin{array}{ll} {\rm ess\ sup}_\Omega (|u|), & s=0, \\
\inf\left\{t\in [0, \infty) \mid \mathfrak M_u(t)\leq s\right\}, &  s\in (0, +\infty).\end{array}\right. \label{u-sharp} \eeq
By definition, $u^\sharp$ is non--increasing, and $u^\sharp(s)>t$ if and only if $\mathfrak M_u(t)>s$ for $s>0$ and $t\geq0$, since $\mathfrak M_u$ is right-continuous.
With this, we define a function $u^*: \Omega^*\to [0, \infty)$ by
\beqn
u^*(x):=u^\sharp\left(\omega_N H(x)^N\right),\qquad x\in\Omega^*.
\eeqn
By Lemma \ref{lem31}, $\omega_NH(x)^N$ is the volume of the Wulff ball $W^n_{H(x)}$ for a fixed $x\in \Omega^*$, which means that $u^*(x):=u^\sharp\big(\mu(W^n_{H(x)})\big)$. Moreover, $u^*$ has the following properties.
\begin{prop}\label{prop41}

(1) For any $t>0$, we have $ \mathfrak M_u(t)=\mu \big(\{x\in \Omega^*\mid u^*(x)>t\}\big)$, i.e.,
\beq m\big(\{x\in \Omega\mid |u(x)|>t\}\big) = \mu \big(\{x\in \Omega^*\mid u^*(x)>t\}\big). \label{m-mu}\eeq
(2) If $u\in L^p(\Omega, \mathfrak m)$ for $1\le p<\infty$, then $u^*\in L^p(\Omega^*, \mu)$ with $\|u\|_{L^p(\Omega, \mathfrak m)}=\|u^*\|_{L^p(\Omega^*, \mu)}$.
\end{prop}

\begin{proof}
(1) By definition of $u^\sharp$, $u^\sharp(s)>t$ if and only if $\mathfrak M_u(t)>s$ (up to a null measure set). Thus, by definition of $u^*$, we have
\beq \{x\in\Omega^*\mid u^*(x)>t\}&=&\left\{x\in\Omega^*\mid u^\sharp\left(\omega_NH(x)^N\right)>t \right\}\nonumber  \\
&=& \left\{x\in\Omega^*\mid \mathfrak M_u(t)> \omega_N H(x)^N \right\} \nonumber  \\
&=& \left\{x\in\Omega^*\mid H(x)< \big(\mathfrak M_u(t)/\omega_N\big)^{1/N} \right\}= W_{r_t}^n\cap \Omega^*, \label{W-Omega}\eeq where $r_t:=\big(\mathfrak M_u(t)/\omega_N\big)^{1/N}$.  From this, we have $\mathfrak M_u(t)=\omega_N r_t^{N}$. On the other hand, by definition of $\Omega^*$ and Lemma \ref{lem31}, we have  $\mathfrak M_u(t)\leq m(\Omega)=\mu(\Omega^*)=\omega_Nr^N$ for some $r>0$. Thus $r_t\leq r$ and hence $W_{r_t}^n\subseteq W_{r}^n=\Omega^*$. Hence $W_{r_t}^n\cap \Omega^*=W_{r_t}^n$. It follows from this and (\ref{W-Omega})  that
$ \{x\in\Omega^*\mid u^*(x)>t\}= W_{r_t}^n$,  which means that
$$\mu\{x\in\Omega^*\mid u^*(x)>t\}=\mu(W_{r_t}^n)=\omega_Nr_t^N=\mathfrak M_u(t). $$

(2) It is a standard result that the layer cake formula holds on a measure space equipped with a positive Borel measure (\cite{LL}). From this and (\ref{m-mu}), one obtains
\beqn \int_{\Omega^*}(u^*)^p\, d\mu_{H, N} = \int_0^\infty p t^{p-1}\,\mu\left(\left\{x\in \Omega^*\mid u^*(x)>t\right\}\right)\,dt = \int_0^\infty p t^{p-1}\mathfrak M_u(t)\,dt = \int_\Omega |u|^p\,d\mathfrak m. \eeqn This finishes the proof.
\end{proof}

From definition and Proposition \ref{prop41}, $u^*$ is indeed the  anisotropic rearrangement function of $|u|$ on $\Omega^*$ with respect to $H$. Now let $u$ be a {\it fast decaying} function on $(M, F, \mathfrak m)$, i.e., $m(\{x\in M||u(x)|>t\})<+\infty$ for each $t>0$. For such a function $u$, we define
$\Omega_t: =\{x\in M||u(x)|>t\}$ for $t>0$ and the anisotropic rearrangement of $\Omega_t$ is $W^n_{r_t}\subset \mathbb{R}^n$ as before, where $r_t: =\left(m(\Omega_t)/\omega_N\right)^{1/N}$. It is easy to see that $m(\Omega_t)=\mu(W^n_{r_t})<\infty$ by Lemma \ref{lem31} and $m(\Omega_t)$ is non--increasing in $t$ and $\lim_{t\to \infty} m(\Omega_t)=0$. In this case, $u^\sharp(s)<\infty$ for any $s>0$. Similarly, we define $u^*: \mathbb R^n\to [0, \infty)$ by $u^*(x):=u^\sharp\left(\omega_N H(x)^N\right)$ for any $x\in\mathbb R^n$, where $u^\sharp$ is defined by \eqref{u-sharp} in which $\Omega$ and $\mathfrak M_u(t)$ are respectively replaced by $\Omega_t$ and $m(\Omega_t)$. Denote by $\Omega_t^*: =\{x\in \mathbb R^n\mid u^*(x)>t\}$. Thus, by Proposition \ref{prop41}, we have the following result.

\begin{cor}\label{cor41} Let $u: M\to \mathbb R$ be a fast decay function on $(M, F, \mathfrak m)$. Then
(1) $m(\Omega_t)=\mu(\Omega^*_t)$ for any $t>0$; (2) if $u\in L^p(M, \mathfrak m)$ for $1\le p<\infty$, then $u^*\in L^p(\mathbb R^n, \mu)$ with
$\|u\|_{L^p(M, \mathfrak m)}=\|u^*\|_{L^p(\mathbb R^n, \mu)}$. \end{cor}

\begin{rem}\label{rem41}
{\rm From the proof of Proposition \ref{prop41}(1), we can see that the superlevel sets $\Omega_t^*$ of $u^*$ in $\mathbb R^n$ are a family of concentric Wulff balls $W_{r_t}^n$ of radius $r_t=\big(m(\Omega_t)/\omega_N\big)^{1/N}$ for any $t>0$. In particular, when $H=|\cdot|$ is the standard Euclidean norm, the anisotropic rearrangement coincides with the radially symmetric rearrangement.}\end{rem}

\begin{prop} \label{prop42} Let $(M,F,m)$ be an $n(\ge2)$-dimensional forward complete and noncompact Finsler measure space with Euclidean volume growth, and let $u:M\to\mathbb R$ be a fast decaying function such that
\beqn u\in\operatorname{Lip}_{\mathrm{loc}}(M),\qquad \max\{F^*(x,\pm du)\}\in L^p(M,m),\quad p>1.\eeqn
Assume that  (\ref{isop-ineq}) holds for every Borel set $\Omega\subset M$ with $m(\Omega)<\infty$. Then $u^\sharp\in AC_{\mathrm{loc}}((0,\infty))$.
  \end{prop}
 \begin{proof} Let $T: =\|u\|_{L^\infty(M)}$ and $v: =|u|$.  Since $u$ is fast decaying, $m(\Omega_t)<\infty$ for any $t\in (0, T)$. Fix $0< s_0\leq s_1 < s_2 <\infty$, let $t_1:=u^\sharp(s_2)$ and $t_2:=u^\sharp(s_1)$. Then $t_1\leq t_2$. For any $t\in (t_1, t_2)$, we have $s_1<m(\Omega_t)\leq s_2$ and hence  $m(\Omega_t)\geq s_0$. By (\ref{isop-ineq}) with $\Theta>0$ from the assumption,
 \beq \mathcal P(\Omega_t) \geq N(\Theta\omega_N)^{1/N}s_0^{(N-1)/N}>0, \quad \text{for a.e.}\  t\in (t_1, t_2). \label{isop-lower-bound}\eeq
 Denote $\mathcal A_{t_1, t_2}:=\{x\in M\mid t_1<|u|<t_2\}$. For $t_1<\widetilde t_1<\widetilde t_2<t_2$, the definition of $u^\sharp$ gives
 \beqn m(\mathcal A_{\widetilde t_1, \widetilde t_2})\leq m(\Omega_{\widetilde t_1})-m(\Omega_{\widetilde t_2})<s_2-s_1.\eeqn
 Letting $\widetilde t_1\rightarrow t_1$ and $\widetilde t_2\rightarrow t_2$ yields $m(\mathcal A_{t_1, t_2})\leq s_2-s_1$. Observe that $\left||u(x_1)|-|u(x_2)|\right|\leq \left|u(x_1)-u(x_2)\right|$ for any $x_1, x_2\in M$. Then $|u|\in\operatorname{Lip}_{\mathrm{loc}}(M)$ since $u\in\operatorname{Lip}_{\mathrm{loc}}(M)$.
 From (\ref{BV-coarea}),  (\ref{isop-lower-bound}) and H\"older's inequality, it follows that
 \beq  N(\Theta\omega_N)^{1/N}s_0^{(N-1)/N} |u^\sharp(s_1) -u^\sharp(s_2)|&\leq & \int_{t_1}^{t_2}\mathcal P(\Omega_t)dt=\int_{\mathcal A_{t_1, t_2}}F^*(-dv)d\mathfrak m \nonumber \\
&\leq &\left(\int_{\mathcal A_{t_1, t_2}}F^{*p}(-dv)d\mathfrak m\right)^{1/p}(s_2-s_1)^{1-1/p}. \label{PC-ineq}\eeq
Let $\{(s_{1i}, s_{2i})\}_{i=1}^k$ be any finite collection of pairwise disjoint intervals in $[s_0, s]\subset (0, \infty)$. Since $u^\sharp$ is non--increasing, $\{(u^\sharp(s_{2i}), u^\sharp(s_{1i}))\}_{i=1}^k$ are pairwise disjoint or empty. Hence the corresponding sets $\mathcal A_{u^\sharp(s_{2i}),u^\sharp(s_{1i})}$ are pairwise disjoint. Applying (\ref{PC-ineq}) and summing over $i$ yields
\beqn \sum_{i=1}^k|u^\sharp(s_{1i})-u^\sharp(s_{2i})| \le \frac{\|F^*(-dv)\|_{L^p(M)}}{N(\Theta\omega_N)^{1/N}s_0^{(N-1)/N}}\left(\sum_{i=1}^k(s_{2i}-s_{1i})\right)^{1-1/p}.\eeqn
Note that $F^*(x, -dv)\leq \max\{F^*(x, \pm du)\}$ a.e. on $M$ and $\max\{F^*(x, \pm du)\}\in L^p(M, \mathfrak m)$. Then $F^*(x, -dv)\in L^p(M, \mathfrak m)$.
 Thus the previous inequality shows the absolute continuity of $u^\sharp$ on $[s_0,s]$.
Since $0<s_0<s<\infty$ are arbitrary, $u^\sharp\in AC_{\mathrm{loc}}((0,\infty))$.
 \end{proof}

As an application, we prove the P\'{o}lya-Szeg\H{o} inequality on Finsler measure spaces, which is crucial in the subsequent arguments. In the following, we simply write $d\mu$ instead of $d\mu_{H, N}$.

\begin{thm}\label{thm41}
Let $(M, F, \mathfrak m)$ be an $n\,(\ge2)$-dimensional forward complete and noncompact Finsler measure space with ${\bf {Ric}}_N\ge0$ for $N\in [n, \infty)$ and having the Euclidean volume growth. Let \((\mathbb{R}^n, H, \mu)\) be the weighted Minkowski measure space endowed with an absolutely homogeneous (i.e., reversible) Minkowski metric $H$ and $u: M\to \mathbb R$ be a fast decay function such that $F^*(x, \pm du)\in L^p(M, \mathfrak m)$ for $p>1$. If $u\in {\rm{Lip}}_{\rm{loc}}(M)\setminus\{0\}$ with $\mathcal L^1(C_{|u|})=0$ and $u^*$ is the anisotropic rearrangement function of $|u|$ with respect to $H$, then
\beq \label{PS}
\int_M \max\left\{F^{*p}(x, \pm du)\right\}\,d\mathfrak m\ge \Theta^{p/N}\int_{\mathbb{R}^n} H^{*p}(du^*)\,d\mu, \eeq where $\Theta$ is given by (\ref{AVR}). Moreover, the equality holds in \eqref{PS} if and only if
\beq \left\{\begin{array}{ll} \mathcal{P}(\Omega_t)=N\left(\Theta\omega_N\right)^{1/N}\, m(\Omega_t)^{(N-1)/N}, \\
 F^*(-d|u|)=c_t \quad  \nu_t{\rm{-a. e.\ on}}\ \Gamma_t, \end{array}\right. \quad {\rm{for \ a.e.\ }}\ t\in (0, T), \label{PP} \eeq and $\max\{F^*(x, du), F^*(x, -du)\}=F^*(-d|u|)$  a.e. on $M$, where $\Omega_t=\{x\in M\mid |u(x)|>t\}$ and $T=\operatorname*{ess\,sup}_M|u|$ defined as before,  $d\nu_t: =d\nu_t^-$ the area measure from Remark \ref{rem21} on the reduced boundary $\Gamma_t:= \partial^*\Omega_t$ (identified a.e. with the noncritical level set below), and $c_t$ is a positive constant depending on $t$. \end{thm}

\begin{proof} We keep the notations as in the proof of Proposition \ref{prop42}. For $t\in (0, T)$, by Corollary \ref{cor41} and Remark \ref{rem41},  $\Omega_t^*$ is a Wulff ball $W^n_{r_t}$ centered at the origin, where $$r_t=(m(\Omega_t)/\omega_N)^{1/N}>0, \qquad m(\Omega_t)=\mu(\Omega_t^*)=\mu(W_{r_t}^n)=\omega_Nr_t^N.$$
 Since $u$ is a fast decaying, $m(\Omega_t)<\infty$. By Theorem \ref{thm21}, (\ref{isop-ineq}) holds on $\Omega_t$. Moreover, Proposition \ref{prop31} gives the perimeter of the model Wulff ball. Hence
 \beq \mathcal P(\Omega_t)\geq  N\left(\Theta\omega_N\right)^{1/N}\, m(\Omega_t)^{(N-1)/N}=\Theta^{1/N}\mathcal P_{H, N}(W_{r_t}^n).\label{isop-ineq**}\eeq
Further, $\mathcal P(\Omega_t)<\infty$ for a.e. $t>0$. Indeed, since $u$ is fast decaying, $m(\Omega_\delta)<\infty$ for any $\delta>0$. Moreover,
$ F^*(-dv)\le\max\{F^*(du),F^*(-du)\} \ \mathfrak m\text{--a.e. on }M.$
By H\"older's inequality, we have
\beqn \int_{\Omega_\delta}F^*(-dv)\,dm \le\|F^*(-dv)\|_{L^p(M,m)}m(\Omega_\delta)^{1-1/p}<\infty. \eeqn
From this and (\ref{BV-coarea}), one obtains $ \int_\delta^\infty\mathcal P(\Omega_t)\,dt =\int_{\{v>\delta\}}F^*(-dv)\,dm<\infty,$  which means that $\mathcal P(\Omega_t)<\infty$ for a.e. $t>\delta$. By the arbitrariness of $\delta$, $\mathcal P(\Omega_t)<\infty$ for a.e. $t>0$.

Let $D_v$ be the set of differentiability points of $v$ and $M_v=\{x\in D_v\mid dv(x)\ne0\}$ as before. Write $d\mathfrak m=\rho\,dV_{g_0}$ for some smooth $\rho>0$. By the coarea formula for locally Lipschitz functions, the set $v^{-1}(t)\setminus D_v$ has $\mathcal H_{g_0}^{n-1}$-null measure for a.e. $t$. Since
$\mathcal L^1(C_v)=0$, there are no differentiable critical points on $v^{-1}(t)$ for a.e. $t\notin C_v$. At every differentiable noncritical point of $v^{-1}(t)$, the differentiability implies that the superlevel set has a half-space blow-up, so this point belongs to its essential boundary. Conversely, by continuity, the essential boundary is contained in $v^{-1}(t)$. Since the essential boundary and reduced boundary of a locally finite-perimeter set agree up to a $\mathcal H_{g_0}^{n-1}$-null set (\cite{Fed}), we obtain
\beqn \Gamma_t =\partial^*\Omega_t=v^{-1}(t)\cap M_v  \quad \mathcal H_{g_0}^{n-1} \text{a.e.} \eeqn
for a.e. $t\in(0, T)$.
Since $F^*(-dv)=F(\nabla (-v))$ and the exterior is the direction for $\Omega_t$ in which $v$ decreases, the outward normal vector on $\Gamma_t$ is given by \beq \nu_t: =\nu_t^- =\frac{\nabla (-v)}{F(\nabla (-v))}=\frac{\mathcal L(-dv)}{F^*(-dv)},\label{nu-t}\eeq
and hence the area measure on $\Gamma_t$ corresponding to the outward Finsler unit normal vector $\nu_t$
is $d\nu_t=d\nu_t^-$ given in Remark \ref{rem21}.
From the perimeter representation (\ref{Perimeter*}) and the generalized coarea formula in Remark \ref{rem21}, we get
\beq \mathcal P(\Omega_t)=\int_{\Gamma_t}d\nu_t,\qquad - (m(\Omega_t))'=\int_{\Gamma_t}\frac{1}{F^*(x,-dv)}\,d\nu_t \quad {\rm{for\ a.\ e.}}\ t\in (0, T),\label{M-deriv}\eeq
 which means that $0<-(m(\Omega_t))'<\infty$ for a.e. $t\in (0, T)$ since the derivative of a monotone function is finite almost everywhere. Thus $m(\Omega_t)$ is strictly decreasing.

 Recall that $u^*(x)=u^\sharp (\omega_NH(x)^N)$ and let $h(r):=u^\sharp(\omega_Nr^N)$ for $r>0$. Then  $u^\sharp\in AC_{\rm{loc}}((0,\infty))$ by Proposition \ref{prop42} and hence $h\in AC_{\rm{loc}}((0,\infty))$. Thus $u^\sharp$ and $u^*$ are differentiable a.e. on $\mathbb R^n$. Moreover, since $u^\sharp$ is decreasing, $H$ is reversible and $H^*(dH)=1$, we have
\beqn H^*(du^*)=H^*\left(N\omega_N(u^{\sharp})^\prime(s) H^{N-1}dH\right)=N\omega_N|(u^{\sharp})^\prime(s)|H^{N-1}\ \ {\rm{\ a. e.\ on}}\ M, \label{H-du}\eeqn where $s=\omega_Nr^N$. By Lemma \ref{lem33}, we get
\beq \int_{\mathbb R^n}H^{*p}(du^*)\,d\mu=N\omega_N\int_0^\infty |h'(r)|^p r^{N-1}\,dr. \label{Hu-r}\eeq
On the other hand,  by the definition of the generalized inverse and strictly monotonicity,  $$h(r_t)=u^\sharp(\omega_Nr_t^N)=u^\sharp(m(\Omega_t))=t, \qquad t>0. $$ Let $D_h$ be the set of $r$ where $h$ is not differentiable. Since $h\in AC_{\mathrm{loc}}((0,\infty))$, the one-dimensional Lusin $N$ property implies that
\beqn \mathcal L^1(D_h)=0, \qquad \mathcal L^1(h(D_h))=0. \eeqn
As $h(r_t)=t$, we have $\{t\in(0,T)\mid r_t\in D_h\}\subset h(D_h)$, which means that $r_t\notin D_h$ for a.e. $t\in (0, T)$.
Moreover, $r_t$ is monotone and hence differentiable a.e.. Therefore, by the chain rule, we have for a.e. $t\in(0,T)$,
$$h'(r_t)r_t'= N\omega_Nr_t^{N-1}(u^\sharp(s))'r_t'=(u^{\sharp}(s))'(m(\Omega_t))'=1,$$  which implies that
\beq -(m(\Omega_t))'=\frac {N\omega_Nr_t^{N-1}}{|h'(r_t)|}=\frac {\mathcal P_{H, N}(W_{r_t}^n)}{|h'(r_t)|} \ \ \text{for a. e.}\, t\in (0, T) \label{m-Omega-deriv}\eeq by Proposition \ref{prop31} and the monotonicity of $h$.

Since $h$ is absolutely continuous on each compact subinterval of $(0,\infty)$ and monotone decreasing, the change of variables formula remains valid even if $h$ is constant on an interval. Hence, for $0<\varepsilon<R<T$, we get
\beq \int_\varepsilon^R \mathcal P_{H, N}(W_{r_t}^n)|h'(r_t)|^{p-1}\,dt  = \int_\varepsilon^R N\omega_N r_t^{N-1}|h'(r_t)|^{p-1}\,dt= N\omega_N\int^{r_\varepsilon}_{r_R} |h'(r)|^p r^{N-1}\,dr. \label{int-eps-R}\eeq
Note that $r_t=(m(\Omega_t)/\omega_N)^{1/N}$ is decreasing and $m(\Omega_t)<\infty$ for each $t>0$. Then
\beqn r_0:=\lim_{t\to0^+}r_t\in(0, +\infty], \qquad r_T:=\lim_{t\to T^-}r_t\ge 0.\eeqn
By the definition of the generalized inverse, $h=T$ on $(0,r_T)$ if $r_T>0$, and $h=0$ on $(r_0,\infty)$ if $r_0<\infty$. Thus $h'=0$ a.e. outside $(r_T,r_0)$. Letting $\varepsilon\to0^+$ and $R\to T^-$ in (\ref{int-eps-R}), and using (\ref{Hu-r}), we obtain
\beq \int_0^T\mathcal P_{H,N}(W_{r_t}^n)|h'(r_t)|^{p-1}\,dt=N\omega_N\int_{r_T}^{r_0}|h'(r)|^p r^{N-1}\,dr=\int_{\mathbb R^n}H^*(du^*)^p\,d\mu. \label{PS-change}\eeq
It follows from (\ref{M-deriv}) and H\"older's inequality that
\beqn\label{3.6} \begin{aligned} \mathcal{P}(\Omega_t) &= \int_{\Gamma_t} d\nu_t = \int_{\Gamma_t} \left(F^*(x, -dv)\right)^{-(p-1)/p}
\left(F^*(x, -dv)\right)^{(p-1)/p}\,d\nu_t \\ &\le \left(-(m(\Omega_t))'\right)^{(p-1)/p} \left(\int_{\Gamma_t} F^{*(p-1)}(x, -dv)\,d\nu_t\right)^{1/p} \ \ \ {\rm{for\ a.\ e.}}\ t\in (0, T), \end{aligned} \eeqn
which means that
\beq \int_{\Gamma_t} F^{*(p-1)}(x, -dv)\,d\nu_t \ge\mathcal{P}(\Omega_t)^p\, (-(m(\Omega_t))')^{1-p} \ \ \ {\rm{for \ a.\ e.}}\ t\in (0, T). \label{P-F} \eeq
Combining \eqref{isop-ineq**}, \eqref{m-Omega-deriv} and \eqref{P-F}, we obtain
\beqn \begin{aligned} \int_{\Gamma_t} F^{*(p-1)}(x, -dv)\,d\nu_t &\ge \Theta^{p/N}\,[\mathcal{P}_{H, N}(W_{r_t}^n))]^p\left(\frac {\mathcal P_{H, N}(W_{r_t}^n)}{|h'(r_t)|}\right)^{1-p} \\ &=\Theta^{p/N}\,\mathcal{P}_{H, N}(W_{r_t}^n)\, |h'(r_t)|^{p-1} \\
\end{aligned} \eeqn
for a.e. $t\in (0, T)$. By the generalized co-area formula (see Remark \ref{rem21}) and (\ref{PS-change}), we get
\beq \begin{aligned}\int_M F^{*p}(x, -dv)\,d\mathfrak m
&= \int_0^T \left(\int_{\Gamma_t} F^{*(p-1)}(x, -dv)\,d \nu_t \right)dt \\
&\ge \Theta^{p/N}
\int_0^T \mathcal{P}_{H, N}(W_{r_t}^n)\, |h'(r_t)|^{p-1}dt = \Theta^{p/N}
\int_{\mathbb{R}^n} H^{*p}(du^*)\, d\mu. \end{aligned} \label{PS-1}\eeq
 Since $v=|u|$, we have $dv=du$ on $\{u>0\}$ and $dv=-du$ on $\{u<0\}$ a.e. on $M$, while $dv=0$ a.e. on $\{u=0\}$. Hence
  $F^*(-dv)\leq \max\{F^*(du), F^*(-du)\}$ $\mathfrak m$--a.e. on $M$. Combining this and (\ref{PS-1}) yields \eqref{PS}.

 From the above proof, the equality holds in \eqref{PS} if and only if the equalities hold in \eqref{isop-ineq**} for a.e. $t$, the equality holds in H\"older's inequality for a.e. $t$, and $F^*(-dv)=\max\{F^*(du), F^*(-du)\}$ $\mathfrak m$--a.e. on $M$. Equality in H\"older's inequality is equivalent to $F^*(-d|u|)=c_t$, $\nu_t$--a.e. on $\Gamma_t$ for some $c_t>0$.  This gives exactly (\ref{PP}). \end{proof}

\section{Sharp Sobolev inequality on Finsler measure spaces}

Based on Theorem  \ref{thm31} and Theorem \ref{thm41}, we prove Theorems \ref{thm11} in this section.

\begin{proof} [Proof of Theorem \ref{thm11}] If $u=0$, the inequality is immediate. Let $(\mathbb R^n,H,\mu)$ be a weighted Minkowski space equipped with a reversible Minkowski norm $H$, and let $u^*$ be the anisotropic rearrangement of $|u|$ with respect to $H$. If $\max\{F^*(du),F^*(-du)\}\notin L^p(M,m)$, then the right-hand side of (\ref{F-Sob-ineq}) is infinite and there is nothing to prove. We may therefore assume that this maximum belongs to $L^p(M,m)$. Since $u\in L^{p_N^*}(M,m)$, Chebyshev's inequality implies that
$$ m\big(\left\{x\in M\mid |u(x)|>t\right\}\big)\leq \frac 1 {t^{p_N^*}}\int_M|u|^{p_N^*}d\mathfrak m<\infty \quad \text{for each}\ t>0, $$ that is, $u$ is a fast decay function. Moreover, since $u\in {\rm{Lip}}_{\rm{loc}}(M)$, we have $|u|=\pm u$ around $u\neq 0$. Hence $C_{|u|}\cap (0, \infty)=|C_u|\setminus\{0\}$, which implies that $\mathcal L^1(C_{|u|})=0$ since  $\mathcal L^1(C_{u})=0$. Applying Corollary \ref{cor41} and Theorem \ref{thm41} yields $u^*\in L^{p_N^*}(\mathbb{R}^n)$ and $H^*(du^*)\in L^{p}(\mathbb{R}^n)$ with
\beq \|u\|_{L^{p_{N}^{*}}(M, \mathfrak m)} = \|u^*\|_{L^{p_{N}^{*}}(\mathbb{R}^n, \mu)}, \label{uu-p}\eeq
and
\beq \|\max\{F^{*}(\pm d u)\}\|_{L^{p}(M,  \mathfrak m)} \geq \Theta^{1/N} \|H^{*}(du^*)\|_{L^{p}(\mathbb{R}^n, \mu)}. \label{PS-ineq}\eeq Consequently, $u^*\in \dot W^{1, p}(\mathbb R^n\setminus \{0\}, \mu)$. By Theorem \ref{thm31}, we have
\beq \|u^*\|_{L^{p_{N}^{*}}(\mathbb{R}^n,  \mu)} \leq \mathrm{AT}(N, p) \|H^{*}(du^*)\|_{L^{p}(\mathbb{R}^n, \mu)}. \label{sobineq} \eeq
 Combining \eqref{uu-p}--\eqref{sobineq} yields (\ref{F-Sob-ineq}).

 It remains to prove that \(C_0: =\operatorname{AT}(N, p)\Theta^{-1/N}\) is sharp when $\Lambda=1$.
We argue this by contradiction. Suppose that there exists a constant \(0 < C < C_0\) such that
\beq\label{4.10}
    \|u\|_{L^{p_N^*}(M, \mathfrak m)} \leq C \|F^*(du)\|_{L^p(M, \mathfrak m)}
\eeq
 for all $u \in \dot{W}^{1,p}(M)\cap {\rm{Lip}}_{\rm{loc}}(M)$ with $\mathcal L^1(C_u)=0$. Fix $o\in M$ and denote $r(\cdot):=d_F(o, \cdot)$.
Write $d\mathfrak m=\psi(x)d\mathfrak m_{BH}$ for some smooth $\psi>0$. Since $\lim_{r\to 0}m_{BH}(B_r^+(o))/(\omega_nr^n)=1$ (\cite{Shen1}, \cite{Xia3}), we have $\lim_{r\to 0}\frac{m(B_r^+(o))}{\omega_nr^n}=\psi(o)$. By Proposition \ref{prop21}, we have $\sup_{0<r\leq 1}m(B_r^+(o))/r^n<\infty$. By Proposition \ref{prop21} again, there is a positive constant
$$C':=\max\left\{ m(B^+_1(o)),\ \sup_{0<r\leq 1}\frac{m(B_r^+(o))}{r^n}\right\}<\infty$$  such that $m\big(B_r^+(o)\big) \leq  C' r^n$ when $ 0 < r \leq 1$ and  $m\big(B_r^+(o)\big) \leq  C' r^N$ when $r \geq 1$. Consequently, there is a positive constant $C'$ such that
 \beq\label{4.13} m\big(B_r^+(o)\big) \leq C'(r^n+r^N), \qquad r>0.\eeq
Let $\phi\in C^1([0,\infty))$ be a nonnegative function satisfying $\phi(\infty):=\lim_{t\to\infty}\phi(t)=0$
and
\beq\label{4.11}
\int_0^\infty |\phi'(t)|\,\bigl(t^n+t^N\bigr)\,dt<\infty.\eeq
 Such a function $\phi$ always exists (see the choices of $\phi$ below).
 For any $R>0$, since $\phi(\infty) = 0$,  it follows from the layer-cake formula that
\beq \phi\left(\frac{r(x)}{R}\right) = \int_0^\infty (-\phi'(t)) \mathbf{1}_{\{r(x) < Rt\}} \, dt. \label{phph} \eeq
Observe that
\beqn \int_0^\infty |\phi'(t)| m\big(B_{Rt}^+(o)\big) dt \leq C' \int_0^\infty |\phi'(t)| \left( (Rt)^n + (Rt)^N \right) dt < \infty \eeqn by \eqref{4.11}.
From this and Fubini's Theorem,  \eqref{phph} implies that
\beq\label{4.12} \int_M \phi\!\left(\frac{r(x)}{R}\right) d\mathfrak m = \int_0^\infty (-\phi'(t)) \left( \int_M \mathbf{1}_{\{r(x) < Rt\}} d\mathfrak m \right) dt= \int_0^\infty \bigl(-\phi'(t)\bigr)\,m\bigl(B_{Rt}^+(o)\bigr)\,dt. \eeq
 For simplicity, we write $d\mu$ instead of $d\mu_{H, N}$ in the following. We first claim that
\beq\label{4.14} \lim_{R\to\infty}\frac{1}{R^N}\int_M \phi\!\left(\frac{r(x)}{R}\right) d\mathfrak m=\Theta\int_{\mathbb{R}^n} \phi(H(x)) \, d\mu.\eeq
In fact, set
$V_R(t):=R^{-N}m(B_{Rt}^+(o))$. By \eqref{4.12},
\beq \frac{1}{R^N}\int_M \phi\!\left(\frac{r(x)}{R}\right) d\mathfrak m = \int_0^\infty \bigl(-\phi'(t)\bigr)\,V_R(t)\,dt. \label{phi-R-V}\eeq
 For each fixed $t>0$, we have $\lim_{R\to\infty} V_R(t) = \Theta \omega_N t^N$.
To apply the dominated convergence theorem to \eqref{phi-R-V}, we need an integrable dominating function. By monotonicity, we have
\beqn V_R(t) = t^N \frac{m(B_{Rt}^+(o))}{(Rt)^N} \leq t^N \frac{m(B_t^+(o))}{t^N} = m(B_t^+(o)). \eeqn for all $R \ge 1$.
From \eqref{4.13}--\eqref{4.11}, we obtain
\beqn \int_0^\infty |\phi'(t)|  m(B_t^+(o))  \, dt \leq C' \int_0^\infty |\phi'(t)| (t^n + t^N) \, dt < \infty, \eeqn which means that $\int_0^\infty |\phi'(t)|V_R(t) \, dt<\infty$.
 Therefore, applying the dominated convergence theorem to \eqref{phi-R-V} and using $\lim_{R\to\infty} V_R(t) = \Theta \omega_N t^N$  yield
\beq \lim_{R\to\infty} \frac{1}{R^N} \int_M \phi\left(\frac{r(x)}{R}\right) d\mathfrak m =\lim_{R\to\infty}\int_0^\infty \bigl(-\phi'(t)\bigr)\,V_R(t)\,dt=\Theta \omega_N \int_0^\infty (-\phi'(t)) t^N \, dt. \label{lim-phi} \eeq
Note that $\phi\geq 0$ and $\phi(\infty)=0$. We have
\beqn t^N\phi(t)\leq t^N\left |\int_t^\infty \phi'(s)ds\right|\leq\int_t^\infty t^N|\phi'(s)|ds \leq \int_t^\infty s^N|\phi'(s)|ds. \eeqn
Since $\int_t^\infty s^N|\phi'(s)|ds\leq \int_0^\infty (s^n+s^N)|\phi'(s)|ds<\infty$ by \eqref{4.11}, we have $0\leq t^N\phi(t)<\infty$ and hence $$\lim_{t\to \infty}t^N\phi(t)=\lim_{t\to \infty}\int_t^\infty s^N|\phi'(s)|ds=0.$$
From this and integrating by parts, we get
\beq
N\int_0^\infty \phi(t) t^{N-1} \, dt= \int_0^\infty (-\phi'(t)) t^N \, dt\leq \int_0^\infty |\phi'(t)|t^Ndt\leq \int_0^\infty |\phi'(t)|(t^n+t^N)dt<\infty. \label{g-phi}\eeq
By Lemma \ref{lem33}, applying \eqref{g-H} with $g(t):=\phi(t)$ yields
\beqn
\omega_N \int_0^\infty (-\phi'(t)) t^N \, dt = N\omega_N \int_0^\infty \phi(t) t^{N-1} \, dt= \int_{\mathbb{R}^n} \phi(H(x)) d\mu.
\eeqn
Plugging this in \eqref{lim-phi} yields \eqref{4.14}. The claim is proved.

For any $R>0$, define a function on $M$ by
\beqn u_R(x) := h_1\!\left(\frac{r(x)}{R}\right), \qquad h_1(t) := (1 + t^{p'})^{\frac{p-N}{p}}, \quad t \ge 0.\eeqn
Since $r$ is locally Lipschitz, $u_R$ is locally Lipschitz. If $u_R$ is differentiable at $x\ne o$, then $r$ is differentiable there by the local inverse of $h_1$, since $h_1'(r/R)<0$. By Proposition \ref{prop24*} and its proof, $F^*(dr)=1$ at such points, so $du_R\ne0$. At $o$, the only possible critical value is $u_R(o)=1$. Thus $\mathcal L^1(C_{u_R})=0$. The integrability estimates below also show that $u_R\in\dot W^{1,p}(M)$, so $u_R$ is admissible in (\ref{4.10}).

Let $\phi(t): = (h_1(t))^{p_N^*}=(1+t^{p'})^{-N}$ for $t>0$. Then $\phi'(t) \sim t^{p'-1}$ as $t \to 0$, which means that $t^n|\phi'(t)|\sim t^{n+p'-1}$ as $t\to 0$. Since $n+p'-1>0$, we have $\int_0^1 t^n|\phi'(t)|dt<\infty$. Similarly, since $\phi'(t) \sim t^{-Np'-1}$ as $t \to \infty$, \  $t^N|\phi'(t)|\sim t^{N(1-p')-1}$ as $t\to \infty$, which means that  $\int_1^\infty t^N|\phi'(t)|dt<\infty$ since $N(1-p')-1<-1$. From these, we get
 \beqn
\int_0^\infty |\phi'(t)|\,\bigl(t^n+t^N\bigr)\,dt&=& \int_0^1 |\phi'(t)|\,\bigl(t^n+t^N\bigr)\,dt+\int_1^\infty |\phi'(t)|\,\bigl(t^n+t^N\bigr)\,dt  \\ &\leq & 2\int_0^1 t^n|\phi'(t)|\,dt+2\int_1^\infty t^N|\phi'(t)|\,dt<\infty.  \eeqn  Thus $\phi$ satisfies $\phi(\infty)=0$ and \eqref{4.11}. Hence \eqref{4.14} implies that
 \beq \label{4.15} \lim_{R\to\infty} \frac{1}{R^N} \int_{M} |u_{R}|^{p_{N}^*} d\mathfrak m = \Theta\int_{\mathbb{R}^n} |h_1(H(x))|^{p_{N}^*} d\mu. \eeq
In the same way, let $\phi(t): =|h_1'(t)|^p$. Then $t^n|\phi'(t)|\sim t^{n+p'-1}$ as $t\to 0$. Since $n+p'-1>0$, $\int_0^1t^n|\phi'(t)|dt<\infty$. Similarly, $t^N|\phi'(t)|\sim t^{\frac{1-N}{p-1}}$ as $t\to\infty$. Since $\frac{1-N}{p-1}<-1$, $\int_1^\infty t^{\frac{1-N}{p-1}}dt<\infty$. From these, one obtains that $\int_0^\infty |\phi'(t)|\,\bigl(t^n+t^N\bigr)\,dt<\infty$ as above.  Hence $\phi(t)$ satisfies $\phi(\infty)=0$ and  \eqref{4.11}.   Since $\Lambda_F=1$, we have $F^*(dr)=F^*(-dr)=1$ for a.e. on $M$, and hence $F^*(x, du_R)=\frac 1R\,|h_1'(r(x)/R)|$ for $\mathfrak m$--a.e. on $M$. Applying \eqref{4.14} gives
\beq\label{4.16} \lim_{R\to\infty} \frac{1}{R^{N-p}}\int_M F^{*p}(x, du_R) d\mathfrak m =\Theta\int_{\mathbb{R}^n} H^{*p}[d(h_1(H(x)))] d\mu, \eeq
where we used $H^*(dH)=1$. By Proposition \ref{prop32},  the Wulff--Talenti bubbles \(\pm h_{1}(H(x))\) is an extremal function of the radial weighted Sobolev inequality on $(\mathbb R^n, H, \mu)$ and hence
\beq\label{4.17}
\left(\int_{\mathbb{R}^n}|h_1(H(x))|^{p_{N}^*} d\mu\right)^{1 / p_{N}^*} = \operatorname{AT}(N, p)\left(\int_{\mathbb{R}^n}H^{*p}[d(h_1(H(x)))] d\mu\right)^{1/p}.\eeq
Let
\beqn
Q(R) :=\frac{\left( \int_M F^{*p}(x, du_R) d\mathfrak m \right)^{1/p}} {\left( \int_M |u_R|^{p_N^*} d\mathfrak m \right)^{1/p_N^*}}.\eeqn
From \eqref{4.15}--\eqref{4.17}, $N/p_N^*-(N-p)/p=0$ and $1/p_N^*-1/p=-1/N$, we obtain
\beq\label{4.18}
\lim_{R\to\infty} Q(R)
=\Theta^{1/N}\,\frac{\left( \int_{\mathbb{R}^n} H^*[dh_1(H(x))]^p d\mu \right)^{1/p}} {\left( \int_{\mathbb{R}^n} |h_1(H(x))|^{p_N^*} d\mu\right)^{1/p_N^*}} =\operatorname{AT}(N, p)^{-1}\,\Theta^{1/N}, \eeq equivalently, $\lim_{R\to\infty} Q(R)^{-1}=\operatorname{AT}(N, p)\,\Theta^{-1/N}=C_0$.
However, letting \(u=u_R\) in \eqref{4.10} yields \(Q(R)^{-1} \leq C < C_0\) for any \(R > 0\), which means that $\lim_{R\to\infty} Q(R)^{-1}\leq C< C_0$. This is a contradiction. Thus we obtain the conclusion.\end{proof}

\section{Rigidity of the sharp Sobolev inequality}

In this section, we prove Theorems \ref{thm12}--{\ref{thm13}. We first establish a geometric rigidity result which will be used in the proof of Theorem \ref{thm12}. Recall that $\omega_n={\rm{Vol}}(\mathbb B_1^n) = {\rm{Vol}} (W_1^n)$ (See Section \ref{sec3}).
\begin{prop} \label{prop51}Let $(M, F, \mathfrak m)$ be an $n (\geq 2)$--dimensional  forward complete Finsler measure space with {\bf Ric}$_N\geq 0$ for $N\in [n, \infty)$. Assume that $m(B_r^+(x))=\omega_Nr^N$ for any $x\in M$ and $r>0$.
 Then $N=n$, $\mathfrak m=\mathfrak m_{BH}$,  $\mathbf K\equiv 0$, and $\mathfrak i_x=+ \infty$ for any $x\in M$. In this case, $\mathbf S\equiv 0$. \end{prop}

\begin{proof} For any $x\in M$, since $\lim\limits_{r\to 0}{m_{BH}(B_r^+(x))}/{(\omega_nr^n)}=1$,  $m_{BH}(B_r^+(x))=\omega_nr^n\bigl(1+o(1)\bigr)$ as $r\to 0^+$.
Write $d\mathfrak m=\psi d\mathfrak m_{BH}$ for some smooth $\psi>0$. By the continuity of $\psi$, we obtain
\beq m\bigl(B^+_r(x)\bigr)&=& \int_{B_r^+(x)} \psi(z) d\mathfrak m_{BH}=\psi(x) m_{BH}\bigl(B_r^+(x)\bigr)\bigl(1+o(1)\bigr)\nonumber \\
&=& \psi(x)\,\omega_nr^n\bigl(1+o(1)\bigr) \ (r\to 0^+). \label{m-B} \eeq
On the other hand, $m(B^+_r(x))=\omega_Nr^N$ by the assumption. Consequently,
\beq \omega_N r^{N-n}=\psi(x)\omega_n\bigl(1+o(1)\bigr) \ (r\to 0^+). \label{mm}\eeq
If $N>n$, then the LHS of \eqref{mm} tends to zero as $r\to 0^+$, whereas the RHS tends to $\psi(x)\omega_n >0$,  which is a contradiction. Hence $N=n$ and \eqref{mm} gives $\psi(x)=1$. By the arbitrariness of $x$, we have \(\mathfrak m=\mathfrak m_{BH}\). Moreover, by definition of $\mathbf{Ric}_n$ and the assumption, $\mathbf{Ric}_n\geq0$, which implies that $\mathbf S\equiv 0$. Hence $\dot{\mathbf S}\equiv 0$ and $\mathbf{Ric}_n=\mathbf{Ric}$.

We next prove that $F$ is of zero flag curvature. For any $x\in M$, let
$(r, \theta)$ be the polar coordinate centered at $x$. The distance function  $r(\cdot)=d_F(x, \cdot)$ is smooth for $0<r<\mathfrak i_x$. Write $d\mathfrak m=\sigma(r, \theta)dr\wedge d\theta$. By \eqref{lap-formula} and the Laplacian comparison theorem (\cite{Oh}, \cite{Xia3}), we have
\beq \Delta r=\frac{\partial}{\partial r}\log\sigma(r, \theta)\leq \frac{n-1}r =\frac{\partial}{\partial r}\log r^{n-1}, \qquad 0<r<\mathfrak i_x, \label{Delta-r} \eeq  which means that $\frac{\sigma(r, \theta)}{r^{n-1}}$ is decreasing in $r$  along every radial geodesic before its cut value.  In fact, for any $y\in S_xM$, set $\gamma_y(t)=\exp_x(ty)$. Then $r(\gamma_y(t))=d_F(x, \gamma_y(t))$ is smooth for any $0<t<i_y$. Thus the same Laplacian comparison holds along $\gamma_y$ for  any $0<r<i_y$. By identifying the angular variable $\theta$ with $y\in S_xM$, we obtain for any $y\in S_xM$ and $0<r<\widetilde r<\mathfrak i_x$,
\beq \frac{\sigma(\widetilde r, \theta)}{\widetilde r^{n-1}}\leq \frac{\sigma(r, \theta)}{r^{n-1}}, \  \ {\rm equivalently},\  \ \frac{\sigma(\widetilde r, y)}{\widetilde r^{n-1}}\leq \frac{\sigma(r, y)}{r^{n-1}}.\label{rr}\eeq
Note that
$$m(B_r^+(x))=\int_0^r\left(\int_{S_xM}\sigma(t, \theta)d\theta\right) dt=\omega_nr^n, \qquad r<\mathfrak i_x. $$
Taking the derivative in $r$ gives
\beq \int_{S_xM}\frac{\sigma(r, \theta)}{r^{n-1}} d\theta=n\omega_n\, ({\rm{constant}}),  \qquad 0<r<\mathfrak i_x. \label{vol-der}\eeq Together this with (\ref{rr}) gives
$$n\omega_n=\int_{S_xM}\frac{\sigma(\widetilde r, \theta)}{\widetilde r^{n-1}} d\theta \leq \int_{S_xM}\frac{\sigma(r, \theta)}{r^{n-1}} d\theta=n\omega_n, \qquad {\rm{for}}\  0<r<\widetilde r<\mathfrak i_x, $$ which means that the equality holds in \eqref{rr} for almost every $\theta$. By the continuity of $\sigma(r, \theta)$ with respect to $\theta$, the equality holds for every $\theta\in S_xM$. Since $r$ and $\widetilde r$ are arbitrary in $(0, \mathfrak i_x)$, we obtain $\Delta r=\frac{n-1}r$ for $0<r<\mathfrak i_x$, and hence
\beq \frac{\partial}{\partial r}\left(\Delta r\right)+\frac{(\Delta r)^2}{n-1}=0. \label{Lap-r-eq}\eeq

 Let $\gamma: [0,  \mathfrak i_x)\to M$ be the unit--speed minimizing geodesic with $x=\gamma(0)$ and $y=\dot\gamma(0)\in S_xM$. Then $t=d_F(x, \gamma(t))=r(\gamma(t))$, $\dot\gamma(t)=\nabla r(\gamma(t))$ and $F(\nabla r)=1$. Choose a $g_{\nabla r}$--orthonormal parallel frame fields $e_1, \ldots, e_n=\nabla r$ along $\gamma$. Note that $\nabla^2r(\nabla r, \cdot)=0$. Then, by \eqref{Hessian} and \eqref{torsionfree}--\eqref{compatibility},
\beq \frac{\partial}{\partial r}\left(\nabla^2r(e_i, e_j)\right)&=&\frac {\partial}{\partial r}\left(g_{\nabla r}(D_{e_i}^{\nabla r}\nabla r, e_j)\right)
=g_{\nabla r}\left(D_{\nabla r}^{\nabla r}D_{e_i}^{\nabla r}\nabla r, e_j\right) \nonumber \\
&=& g_{\nabla r}\left(R^{\nabla r}(\nabla r, e_i)\nabla r, e_j\right)+g_{\nabla r}\left(D^{\nabla r}_{[\nabla r, e_i]}\nabla r, e_j\right)\nonumber \\
&=& g_{\nabla r}\left(R^{\nabla r}(\nabla r, e_i)\nabla r, e_j\right)- \sum_k g_{\nabla r}\left(D_{e_i}^{\nabla r}\nabla r, e_k\right)\cdot g_{\nabla r}\left(D_{e_k}^{\nabla r}\nabla r, e_j\right)\nonumber \\
&=& g_{\nabla r}\left(R^{\nabla r}(\nabla r, e_i)\nabla r, e_j\right)- \sum_k \nabla^2 r(e_i, e_k)\cdot \nabla^2r(e_k, e_j)\label{H-R}\eeq for $1\leq i, j\leq n-1$. Since $\nabla r$ is a geodesic field,  $R^{\nabla r}=\hat R$ (the sectional curvature of $g_{\nabla r}$). Hence $g_{\nabla r}\left(R^{\nabla r}(\nabla r, e_i)\nabla r, e_j\right)=- g_{\nabla r}\left(R^{\nabla r}(\nabla r, e_i)e_j, \nabla r\right)$. Taking the trace in \eqref{H-R} with respect to $g_{\nabla r}$ and using ${\mathbf S}\equiv 0$ yield
\beq \frac{\partial}{\partial r}\left(\Delta r\right)+{\bf Ric}(\nabla r)+ \|\nabla^2 r\|^2_{g_{\nabla r}}=0, \label{Hess-r-deriv}\eeq
where we used  $\Delta r={\rm tr}_{g_{\nabla r}}\nabla^2 r$. Moreover, the Cauchy--Schwarz inequality gives
\beq (\Delta r)^2=\left({\rm tr}_{g_{\nabla r}}\nabla^2 r\right)^2\leq (n-1)\|\nabla^2 r\|_{g_{\nabla r}}^2. \label{DH-r}\eeq Combining \eqref{Lap-r-eq} and \eqref{Hess-r-deriv} with  (\ref{DH-r}) yields
\beqn 0\leq {\bf Ric}(\nabla r)= - \frac{\partial}{\partial r}\left(\Delta r\right)-\|\nabla^2 r\|^2_{g_{\nabla r}}= \frac{(\Delta r)^2}{n-1}- \|\nabla^2 r\|^2_{g_{\nabla r}}\leq  0,\eeqn which means that ${\bf Ric}(\nabla r)=0$ and the equality holds in (\ref{DH-r}), i.e.,
$\nabla^2 r(e_i, e_j)= \frac 1r\delta_{ij}$  for $1\leq i, j\leq n-1$.
Since $\nabla r$ is a geodesic field, the flag curvature ${\bf K}(\gamma, \nabla r)$ is the sectional curvature of $g_{\nabla r}$ by Proposition 4.1.2 in \cite{Xia3}. Consequently, by \eqref{H-R}, we get
\beqn \mathbf K(\gamma(t), \nabla r; e_i)&=&g_{\nabla r}\left(R^{\nabla r}(\nabla r, e_i)e_i, \nabla r\right)= -g_{\nabla r}\left(R^{\nabla r}(\nabla r, e_i)\nabla r, e_i\right)\nonumber \\
&=& -\frac{\partial}{\partial r}\left(\nabla^2r(e_i, e_i)\right)-\sum_k \left(\nabla^2 r(e_i, e_k)\right)^2=\frac 1{r^2}-\frac 1{r^2}=0 \eeqn for any $1\leq i\leq n-1$, which means that ${\bf K}(\gamma(t), \dot\gamma(t))= 0$. Letting $t\to 0$ yields ${\bf K}(x, y)=0$.  By the arbitrariness of $(x, y)$, we obtain that $\bf K\equiv 0$, i.e., $F$ is of zero flag curvature.

Finally we prove that $\mathfrak i_x=+\infty$ for any $x\in M$. Suppose, to the contrary, that $\mathfrak i_x<+\infty$ for some $x$. Since $\mathfrak i_x=\inf_{y\in S_xM}i_y$,  there exists $y_0\in S_xM$ with $i_{y_0}<+ \infty$. Choose $r, s$ and $R$ such that $0< r < \mathfrak i_x\leq i_{y_0}< s < R$. Since $s>i_{y_0}$,
$d_F(x, \exp_x(sy_0))<s$. By continuity, there is a nonempty open neighborhood $\mathcal U_x\subset S_xM$ of $y_0$ such that $d_F(x, \exp_x(sy))< s$ for any $y\in \mathcal U_x$.  Let $\gamma_y(t) =\exp_x(ty)$ for $y\in S_xM$ and $\varepsilon_y: =s- d_F(x, \gamma_y(s))>0$. For any $t\geq s$,  $$d_F(x, \gamma_y(t))\leq d_F(x, \gamma_y(s))+d_F(\gamma_y(s), \gamma_y(t))\leq (s-\varepsilon_y)+(t-s)=t-\varepsilon_y<t,$$ which means  $i_y\leq s<R$ for any $y\in \mathcal U_x$. Thus $\min\{i_y, R\}\leq s$ on $\mathcal U_x$ and $\min\{i_y, R\}\leq R$ on $S_xM\setminus \mathcal U_x$. On the other hand, set $a(r, y):= \frac{\sigma(r, y)}{r^{n-1}}>0$ for the above $r\in (0, \mathfrak i_x)$. The radial comparison (\ref{rr}) gives
\beq \frac{\sigma(\widetilde r, y)}{\widetilde r^{n-1}}\leq \frac{\sigma(r, y)}{r^{n-1}}=a(r, y), \qquad 0<r<\widetilde r<i_y \ \text{and}\   r<\mathfrak i_x. \label{r-c}\eeq
This comparison is valid along each ray up to its cut value $i_y$ even if $\widetilde r>\mathfrak i_x$. From this, $m(\mathcal C_x)=0$ and $m(B_r^+(x))=\omega_nr^n$,   one obtains
\begin{align*}  \omega_n(R^n-r^n)&=m(B_R^+(x))-m(B_r^+(x))=\int_{S_xM}\int_r^{\min\{R, i_y\}} \sigma(t,\theta)\,dt\,d\theta \\
    &\leq \frac{R^n-r^n}{n}\int_{S_xM\setminus \mathcal U_x}a(r, \theta)
          \,d\theta +\frac{s^n-r^n}{n}\int_{\mathcal U_x}a(r, \theta)  \,d\theta \\
        &=\frac{R^n-r^n}{n}
          \int_{S_xM}a(r, \theta)\,d\theta -\frac{R^n-s^n}{n} \int_{\mathcal U_x}a(r, \theta)\,d\theta \\
    & =\omega_n(R^n-r^n) -\frac{R^n-s^n}{n} \int_{\mathcal U_x}a(r, \theta)\,d\theta <\omega_n(R^n-r^n), \end{align*}
 where the inequalities follow from  (\ref{r-c}) in the first inequality and (\ref{vol-der}) in the fifth equality.  The strict inequality holds
because $\mathcal U_x$ is a nonempty open set  and $a(r,y)>0$. This contradiction shows \(i_y=+\infty\) for every \(y\in S_xM\), and hence \(i_x=+\infty\). The proof is complete.
\end{proof}

We next prove that the moving geodesic balls arising from the P\'olya--Szeg\H{o} inequality have a common center.
\begin{lem} \label{lem62*} Let $(M, F, \mathfrak m)$ and $u$ be the same as in Theorem \ref{thm12} and $I:=(0,\operatorname*{ess\,sup}_M|u|)$. Suppose that there is a full-measure subset $I_0\subset I$ such that, for every $t\in I_0$,
$$ \Omega_t=B_{r_t}^+(x_t)\ \text{(up to a negligible set)},
\qquad \mathfrak i_{x_t}=+\infty,$$
 where $r_t$ is locally Lipschitz and decreasing on $I$, and the second equality in (\ref{PP}) holds. Then the centers $x_t$ are independent of $t\in I_0$.  \end{lem}
\begin{proof} We first remark that the assumption $\lim_{r\to 0^+}{m(B_r^+(x))}/{(\omega_Nr^N)}=1$ for any $x\in M$ implies that $m(U)>0$ for any nonempty open subset $U\subset M$.  Indeed, for such an open set $U$, we have $B_\varepsilon^+(x)\subset U$ for some $\varepsilon>0$, and the previous limit implies that $m(B_r^+(x))>0$ for all sufficiently small $r>0$. Thus $m(U)>0$.

Let $t_1, t_2\in I_0$ with $t_1<t_2$ and set $\ell: =d_F(x_{t_1}, x_{t_2})$. Then $B_{r_{t_2}}^+(x_{t_2}) \subset B_{r_{t_1}}^+(x_{t_1})$ up to a negligible set, which means that $m\big(B_{r_{t_2}}^+(x_{t_2}) \setminus B_{r_{t_1}}^+(x_{t_1})\big)=0$. Because of this,  we claim that $\ell\leq r_{t_1}-r_{t_2}$, i.e.,
\beq d_F(x_{t_1}, x_{t_2})\leq r_{t_1}-r_{t_2}. \label{d-x}\eeq
In fact, if $\ell + r_{t_2}> r_{t_1}$, choose $s\in(0,  r_{t_2})$ such that $\ell +s> r_{t_1}$. Let $\gamma: [0,\ell]\to M$ be a unit--speed minimizing geodesic from $x_{t_1}$ to $x_{t_2}$, extended beyond $x_{t_2}$. Since $\mathfrak i_{x_{t_1}}=+\infty$, the extended geodesic remains minimizing from $x_{t_1}$. Thus the point $z=\gamma(\ell+s)$ satisfies
  $$d_F(x_{t_1}, z)=\ell +s > r_{t_1}, \qquad   d_F(x_{t_2}, z)=s<r_{t_2}. $$
  By continuity of the distance functions, a neighborhood of $z$ is contained in $B_{r_{t_2}}^+(x_{t_2})\setminus\overline{B_{r_{t_1}}^+(x_{t_1})}$,
which is a nonempty open set and hence has positive measure. This is a contradiction. The claim is proved. The rest of the proof is divided into two steps.

{\it Step 1.} Prove that the center curve $x(t): =x_t$, initially defined on $I_0$, has a locally Lipschitz extension to $I$.

For any $t_1, t_2\in I_0$, if $t_1<t_2$, then $d_F(x_{t_1}, x_{t_2})\leq |r_{t_1}-r_{t_2}|$ by (\ref{d-x}). Similarly, if $t_1>t_2$, then $$d_F(x_{t_1}, x_{t_2})\leq \Lambda d_F(x_{t_2}, x_{t_1})\leq \Lambda(r_{t_2}-r_{t_1})=\Lambda |r_{t_1}-r_{t_2}|.$$ Consequently, $d_F(x_{t_1}, x_{t_2})\leq \Lambda |r_{t_1}-r_{t_2}|$ for any $t_1, t_2\in I_0$. Note that $ r_t$ is locally Lipschitz in $t$. Hence,
the curve $x(t)=x_t$ is Lipschitz on $I_0$.

Further, we prove that $x(t)$ has a unique locally Lipschitz extension to $I$. In fact, since $I_0\subset I$ has full--measure, i.e., $\mathcal L^1(I\setminus I_0)=0$,    $I_0$ is dense in $I$. For any $t\in I$, the conclusion follows if $t\in I_0$. Otherwise, choose a relatively compact subset $[a, b]$ in $I$ such that $t\in [a, b]\setminus I_0$. Then there is a sequence $\{t_j\}$ in $[a, b]\cap I_0$ such that $t_j\to t$ as $j\to \infty$. On the other hand, for any $t_j\in [a, b]\cap I_0$ and $t^*\in I_0$ with $t^*<a$, by (\ref{d-x}), we have $d_F(x_{t^*}, x_{t_j})< r_{t^*}$, i.e., $x_{t_j}\in B^+_{r_{t^*}}(x_{t^*})$. Since $\overline{B^+_{r_{t^*}}(x_{t^*})}$ is compact by Hopf-Rinow's Theorem.  Thus $\{x_{t_j}\}$ has a convergent subsequence, still denoted by $\{x_{t_j}\}$, and $\lim_{j\to \infty}x_{t_j}=p$. Similarly, we choose another sequence $\{s_j\}$ in $[a, b]\cap I_0$ such that $s_j\to t$ as $j\to \infty$. We obtain that $\lim_{j\to \infty}x_{s_j}=q$ in the same way. Since $x(t)$ is Lipschitz on $I_0$, we have
  $$d_F(x_{t_j}, x_{s_j})\leq C|t_j-s_j|\le C\bigl(|t_j-t|+|s_j-t|\bigr) \rightarrow 0 \, (j\to \infty).$$
  By continuity of the distance function, we have $d_F(p, q)=0$, i.e. $p=q$. Thus we can define $x(t):=\lim_{s\to t, s\in I_0}x(s)$, which is well defined. Since $t\in I\setminus I_0$ is arbitrary,  $x=x(t)$ has a unique extension to $I$. Moreover, Since $\overline I_0=I$,  for any $s, t\in [a, b]\Subset I$, choose the sequences $\{s_j\}$ and $\{t_j\}$ in $I_0$ such that $\lim_{j\to \infty}s_j=s$ and $\lim_{j\to \infty}t_j=t$, which implies that $\lim_{j\to \infty}x(s_j)=x(s)$ and $\lim_{j\to \infty}x(t_j)=x(t)$. Hence,
 $$ d_F(x(s),x(t))=\lim_{j\to\infty}d_F(x(s_j),x(t_j))\le C\lim_{j\to\infty}|s_j-t_j|=C|s-t|,$$ which means that $x(t)$ is Lipschitz on $[a, b]$. Hence $x(t)$ is locally Lipschitz on $I$.

{\it Step 2}. Prove that $x'(t)=0$ a.e. on $I$.

Since $v:=|u|$ is locally Lipschitz, it is differentiable a.e. on $M$.
Thus $\mathcal L^1(C_u)=0$ implies that $\mathcal L^1(C_v\cap I)=0$. Based on this, the local Lipschitz regularity of $x(t)$ and the coarea formula, we can choose $t_0\in I_0$ such that both $x(t)$ and $r_t$ are differentiable at $t_0$, $t_0\notin C_v$, $v$ is differentiable at $\nu_{t_0}$--almost every point on $\Gamma_{t_0}$, and the second equality in (\ref{PP}) holds $\nu_{t_0}$--a.e. on $\Gamma_{t_0}$. These properties hold simultaneously for almost every $t_0\in I$. Note that $t_0\notin C_v$ ensures that $dv\neq 0$ at any differentiable point on $\Gamma_{t_0}$.

Let $x_0:=x(t_0)$, $r_0:=r_{t_0}$ and $\Sigma_{t_0}:=\partial B_{r_0}^+(x_0)$.  We claim that $v=t_0$ on $\Sigma_{t_0}$. In fact,  $\Omega_{t_0}=B^+_{r_0}(x_0)$ up to a negligible set, i.e., $m(\Omega_{t_0}\triangle B^+_{r_0}(x_0))=0$. If $v(z)>t_0$ for some $z\in  \Sigma_{t_0}$,  there is a neighborhood $U$ of $z$  contained in $\Omega_{t_0}$ by continuity of $v$. Thus $U\setminus \overline{B^+_{r_0}(x_0)}$ contains a nonempty open set $V$ on which $v>t_0$, which means that $V\subset \Omega_t\setminus \overline {B^+_{r_0}(x_0)}$. This is impossible since $m(V)>0$, but $m(\Omega_t\setminus \overline {B^+_{r_0}(x_0)})=0$. Similarly, that $v<t_0$ on $\Sigma_{t_0}$ is also impossible. Thus the claim is proved.

 Since $\mathfrak i_{x_0}=+\infty$,  the map $y\mapsto\exp_{x_0}(r_0y)$ is a diffeomorphism from $S_{x_0}M$ onto $\Sigma_{t_0}$. Since $t_0\notin C_v$,  $\Sigma_{t_0}$ is a smooth hypersurface on which the area measure $d\nu_{t_0}$ is a smooth positive measure induced by $\mathfrak m$ with respect to $g_{\nu_{t_0}}$,  where $\nu_{t}$ is defined by (\ref{nu-t}). On the other hand, for any $y\in S_{x_0}M$, the Riemannian metric $g_{x_0}(y)=(g_{ij}(x_0, y))$ induces a standard Riemannian measure on $S_{x_0}(M)$. Thus these two measures are
mutually absolutely continuous via the diffeomorphism \(y\mapsto\exp_{x_0}(r_0y)\), which pulls the null sets on $\Sigma_{t_0}$ back to the null sets on $S_{x_0}M$. In particular, there is a full--measure subset $\mathcal U_{x_0}\subset S_{x_0}(M)$ such that, for any $y\in \mathcal U_{x_0}$, $v$ is differentiable at $z_0: =\exp_{x_0}(r_0y)\in \Sigma_{t_0}$ and the second equality in (\ref{PP}) holds at $z_0$.

  Let $\gamma_{t_0}: [0, r_0]\to M$ be the unit--speed minimizing geodesic from $x_0=\gamma_{t_0}(0)$ to $z_0=\gamma_{t_0}(r_0)$.  Since $z_0\notin \mathcal C_{x_0}$, there is a neighborhood $(t_0-\varepsilon, t_0+\varepsilon)$ of $t_0$ such that $z_0\notin \mathcal C_{x(t)}$ for $t\in (t_0-\varepsilon, t_0+\varepsilon)$. Thus there are a family of (unique) unit--speed minimizing geodesics $\gamma_t: [0, \ell_t]\to M$ from $x(t)$ to $z_0$ for any $t\in (t_0-\varepsilon, t_0+\varepsilon)$ and $\ell_t=d_F(x(t), z_0)$. Note that $t\in (t_0-\varepsilon, t_0+\varepsilon)$ if and only if $r_t\in (r_{t_0+\varepsilon}, r_{t_0-\varepsilon})$ since $r_t$ is continuous and decreasing in $t$. Define a variation of $\gamma_{t_0}$ by $\sigma(t, s): = \gamma_t(s\ell_t)$  with $\sigma(t_0, s)=\gamma_{t_0}(s)$, where $s\in [0, 1]$ and $t\in (t_0-\varepsilon, t_0+\varepsilon)$. Then the length of $\sigma(t, s)|_{[0,1]}$ is given by $L(t)=d_F(x(t), \gamma_t(\ell_t))$ for each $t$.  If $x=x(t)$ is differentiable at $t_0$, then, by the first variation formula of arc length,  \beq \frac d{dt}\big(d_F(x(t), \gamma_t(\ell_t))\big) |_{t=t_0}= -g_y(y, x'(t_0)), \qquad y=\dot\gamma_{t_0}(0)\in S_{x_0}M.\label{first-var}\eeq

On the other hand, for any fixed $y\in \mathcal U_{x_0}$, choose a local smooth frame $\{e_1, \ldots, e_n\}$ around $x_0$ and write $y=y^ie_i(x_0)$. Define $$\tilde y(t, y):=(y^ie_i)\mid_{x(t)}, \qquad \hat y(t, y):=\frac{\tilde y(t, y)}{F(x(t), \tilde y(t, y))}.$$ Then $\hat y(t_0, y)=y$ with $F(x(t), \hat y(t, y))=1$. Since $x(t)$ is differentiable at $t_0$, so is $\hat y(t, y)$. Set
$$z(t, y):=\exp_{x(t)}( r(t)\hat y(t, y)).$$  Then $z(t, y)$ is differentiable at $t_0$ and $z(t_0, y)=z_0$. For any $t\in I_0$ sufficiently close to $t_0$, we have $z(t, y)\in \partial B^+_{ r_t}(x_t)$. The same continuity and full--measure argument used for $v=t$ on $\Sigma_{t_0}$ gives  $v(z(t, y))=t$ on $\partial B^+_{ r_t}(x_t)$ for $t\in I_0$ sufficiently close to $t_0$. Moreover, $d_F(x(t), z(t, y))=r(t)$ in this range of $t$.  Since $I_0$ is dense in $I$, and all functions in this equality are continuous in $t$, $v(z(t, y))=t$ and $d_F(x(t), z(t, y))=r(t)$ for any $t\in I$ sufficiently close to $t_0$.  Since $\mathfrak i_{x_0}=+\infty$, $d_F(x_t, \cdot)$ is smooth near $(x_0, z_0)$. Differentiating these two equation at $t_0$ and using (\ref{first-var}) yield
\beq r'(t_0)=-g_y(y, x'(t_0))+d_zd_F(x_0, z_0)\big(z'(t_0, y)\big), \qquad  dv_{z_0}\big(z'(t_0, y)\big)=1, \label{rt-u} \eeq where $d_zd_F(x_0, z)$ denotes the differentiation of $d_F(x_0, z)$ with respect to  $z$.

At $\mathcal H_{g_0}^{n-1}$-a.e. point $z_0\in\Sigma_{t_0}$, the function $v$ is differentiable. Since $t_0\notin C_v$, $dv_{z_0}\ne0$. Moreover,
since $\Sigma_{t_0}$ is a level set of both $v$ and $d_F(x_0, \cdot)$, their differentiations at $z_0$ are colinear.
 Moreover, $v\geq t_0$ in $B_{r_0}^+(x_0)$ and $v=t_0$ on  $\Sigma_{t_0}$. Thus $v$ decreases in the outward radial direction, while $d_F(x_0, \cdot)$ increases. Hence, $dv|_{z_0}=-\lambda d_zd_F(x_0, z_0)$ for some $\lambda>0$. Since $F^*(-dv)=c_{t_0}$ $\nu_t$--a.e. on $\Gamma_{t_0}$ by the second equality in \eqref{PP} and $F^*(d_zd_F(x_0, z_0))=1$, we have $\lambda = c_{t_0}=F^*(-dv)$ and hence $-dv|_{z_0}=c_{t_0} d_zd_F(x_0, z_0).$  Combining this and the second equality in (\ref{rt-u}) together gives $$d_zd_F(x_0,z_0)(z'(t_0, \theta))=- 1/c_{t_0}.$$  Plugging this in the first equality in (\ref{rt-u}) yields $g_y(y,x'(t_0))=C(t_0)$, where $C(t_0): =-r'(t_0)-1/{c_{t_0}}$, which is independent of $y$. Since \eqref{PP}$_2$ holds $\nu_t$--a.e. on $\Gamma_{t_0}$, $g_y(y, x'(t_0))=C(t_0)$ for any $y\in \mathcal U_{x_0}$. By the continuity of the function $y\to g_y(y, \cdot)$, $$g_y(y,x'(t_0))=C(t_0), \qquad \forall y\in S_{x_0}(M).$$

Let $\xi: =\mathcal L^{-1}(y)\in T_{x_0}^*M$. Then $$F^*(\xi)=F(y)=1, \qquad \xi(x'(t_0))=g_y(y, x'(t_0))=C(t_0).$$  If $x'(t_0)\neq 0$, we choose $\eta\in T^*_{x_0}M\setminus\{0\}$ such that $\eta(x'(t_0))>0$. Let $$\xi^+: =\eta/F^*(\eta), \qquad \xi^-: =-\eta/F^*(-\eta).$$  Then $F^*(\xi^+)=F^*(\xi^-)=1$ and hence $\xi^+(x'(t_0))=\xi^-(x'(t_0))=C(t_0)$. However, $\xi^+(x'(t_0)>0$ and $\xi^-(x'(t_0))<0$ by the choice of $\eta$. This is a contradiction. Hence $x'(t_0)=0$. Since $t_0$ was chosen from a full-measure subset of $I$, $x'(t)=0$ for a.e. $t\in I$. Since $x(t)$ is locally absolute continuous,  it is constant. The proof is complete.
\end{proof}

\begin{proof} [Proof of Theorem \ref{thm12}] We keep the notations in the proof of Theorem \ref{thm11}.  Write $d\mathfrak m=\psi\,d\mathfrak m_{BH}$. Since $\lim_{r\to 0^+}m(B^+_r(x))/(\omega_Nr^N)=1$ for any $x\in M$, as in the proof of Proposition \ref{prop51},  we have $N=n$ and $\psi\equiv1$, i.e., $\mathfrak m=\mathfrak m_{BH}$. Hence ${\bf Ric}_n\geq0$ implies $\mathbf S\equiv0$. Equality in (\ref{F-Sob-ineq}), together with Theorem \ref{thm31} and Theorem \ref{thm41}, implies that $u^*$ is an extremal function in Theorem \ref{thm31} and that all the equality conditions in Theorem \ref{thm41} hold. Since $u^*\ge0$, we  have
\beqn u^*(x)=\bigl(a+bH(x)^{p'}\bigr)^{(p-N)/p}, \qquad a, b>0, \ \ p'=\frac{p}{p-1}.\eeqn
Denote $v=|u|$ and $T ={\rm ess\ sup}_Mv$ as before. Then $u^*(x)>t$ if and only if $H(x)<r_t$, where
 \beq r_t= \left(\frac{t^{\frac{p}{p-N}} - a}{b}\right)^{\frac{1}{p'}}, \ \ \ \ \ {\rm{for\ any}}\ t\in (0, T)=\left(0, a^{\frac{p-N}p}\right).  \label{r-t}\eeq
 In particular, $r_t$ is smooth and decreasing, and $\lim_{t\to T^-}r_t= 0$. Moreover, $m(\Omega_t)=\omega_Nr_t^N$.

By Theorem \ref{thm21} and the equality conditions in (\ref{PP}), there is a full-measure subset $I_0\subset(0,T)$ such that, for every $t\in I_0$, the set $\Omega_t$ is bounded up to a null measure set, the first equality in (\ref{PP}) holds, and the second equality in (\ref{PP}) holds on the corresponding level set. Fix a point $x_\ast\in M$, we choose $R_t>0$ such that $m(\Omega_t\setminus B_{R_t}^+(x_\ast))=0$ for each $t\in I_0$, and set $\widetilde\Omega_t:=\Omega_t\cap B_{R_t}^+(x_\ast)$. Then $\widetilde\Omega_t$ is a bounded Borel representative of $\Omega_t$. Since the perimeter is defined by relaxation in (\ref{Perimeter}), this modification does not change its measure or perimeter. Hence $\widetilde\Omega_t$ also saturates the isoperimetric inequality in Proposition \ref{prop24}. By Proposition \ref{prop24}, there is a unique point $x_t\in M$ such that
\beqn \widetilde\Omega_t=B_{\widetilde r_t}^+(x_t)\quad\text{up to a null set}, \qquad \widetilde r_t:=\left(\frac{m(\widetilde\Omega_t)}{\Theta\omega_N}\right)^{1/N}=\left(\frac{m(\Omega_t)}{\Theta\omega_N}\right)^{1/N}.\eeqn
Fix $t_0\in I_0$,  set $o:=x_{t_0}$ and $\widetilde r_0:= \widetilde r_{t_0} =\left({m(\Omega_{t_0})}/{(\Theta\omega_N)}\right)^{1/N}$.
The measure disintegration in Proposition \ref{prop24} for $\widetilde\Omega_{t_0}$ gives a probability measure $\mathfrak q$ on $\partial B_{\widetilde r_{0}}^+(o)$ such that
\beqn \mathfrak m=\int_{\partial B_{\widetilde r_{0}}^+(o)}\mathfrak m_\alpha\,\mathfrak q(d\alpha), \qquad \mathfrak m_\alpha=(\gamma_\alpha)_\# \left(N\omega_N\Theta s^{N-1}\,ds\right), \eeqn where $\gamma_\alpha$ is the unit-speed minimizing geodesic ray with $\gamma_\alpha(0)=o$ and $\gamma_\alpha(\widetilde r_{0})=\alpha$ for $\mathfrak q$-a.e. $\alpha$. Note that $\int_{\partial B^+_{\widetilde r_0}(o)}\mathfrak q(d\alpha)=1$. Then, for any $r>0$,
\beqn m(B_r^+(o)) =\int_{\partial B_{\widetilde r_0}^+(o)} m_\alpha(B_r^+(o))\,\mathfrak q(d\alpha)=N\omega_N\Theta\int_0^r s^{N-1}\,ds=\omega_N\Theta r^N. \eeqn
Since $\lim_{r\to 0}\frac{m(B_r^+(o))}{\omega_N r^N}=1$, letting $r\to 0^+$ in the previous equality yields $\Theta=1$.
Further, by Proposition \ref{prop21},  $m(B_r^+(x))/r^N$ is non-increasing in $r$ for any $x\in M$. Moreover, its limits at zero and infinity are respectively $\omega_N$.  Consequently,
\beqn m(B_r^+(x))=\omega_Nr^N, \qquad \text{for any }x\in M\text{ and }r>0. \eeqn
By Proposition \ref{prop51},  $\mathbf K\equiv0$ and $\mathfrak i_x=+\infty$ for any $x\in M$.
Since $\Theta=1$, we have $\widetilde r_t=r_t$ for all $t\in I_0$. Since $r_t$ is smooth and strictly decreasing, Lemma \ref{lem62*} shows that $x_t=o$ for all $t\in I_0$.

 Let $\mathcal I\subset I_0$ be a countable and dense subset. For each $t\in \mathcal I$, there is a set $E_t\subset M$ with null measure such that $x\in \Omega_t$ if and only if $d_F(o, x)< r_t$ for $x\in M\setminus E_t.$  Set $E=\cup_{t\in \mathcal I}E_t$. Since $\mathcal I$ is countable,  $m(E)=0$. Thus, for any  $x\in M\setminus E$, we get from (\ref{r-t})
 \beqn |u(x)|=\sup\{t\in \mathcal I \mid|d_F(o, x)<r_t\}=\left(a+bd_F(o, x)^{p'}\right)^{(p-N)/p}. \eeqn  By continuity, this equality holds for every $x\in M$, which proves (\ref{u-func}).

  It remains to prove that $\Lambda_o=1$. Since $\max\{F^*(x, du), F^*(x, -du)\}=F^*(-d|u|)$ a.e. on $M$, we have $F^*(-dr)\leq F^*(dr)=1$ a.e. on $M\setminus\{o\}$ by (\ref{u-func}). On the other hand, since $\mathfrak i_o=+\infty$, $r=d_F(o, \cdot)$ is smooth on $M\setminus\{o\}$, which implies that  $F^*(dr)$ and $F^*(-dr)$ is continuous on $M\setminus\{o\}$. Consequently, $F^*(-dr(x))\leq F^*(dr(x))=1$ for any $x\neq o$.
For any $y\in S_oM$, let $\gamma :[0, +\infty)\rightarrow M$ be the unit--speed minimizing geodesic with $\gamma(0)=o$ and $\dot\gamma(0)=y$. Since $\mathfrak i_o=+\infty$, $\gamma$ is globally minimizing and hence $\dot\gamma(s)=\nabla r(\gamma(s))$ for $s>0$. Note that $dr=\mathcal L^{-1}(\nabla r)$ (see Section \ref{sec22}). Then $ F^*(-\mathcal L^{-1}(\dot\gamma(s)))\leq F^*(\mathcal L^{-1}(\dot\gamma(s)))=1$ for $s>0$. Letting $s\rightarrow 0^+$ gives $F^*(o, -\mathcal L^{-1}(y))\leq F^*(o, \mathcal L^{-1}(y))=1$ by the continuity of $\mathcal L$. Let $\xi=\mathcal L^{-1}(y)$. Then $\xi\in T_o^*(M)$ with $F^*(o, \xi)=1$. From this and the homogeneity of $F$, we obtain that $F^*(o, -\xi)\leq F^*(o, \xi)$ for any $\xi\in T_o^*(M)\setminus\{0\}$. Since $\xi$ is arbitrary, replacing $\xi$ with $-\xi$ yields the reverse inequality and hence  $F^*(o, \xi)= F^*(o, -\xi)$ for any $\xi\in T_o^*M$. Thus  $\Lambda^*_o=1$, equivalently, $\Lambda_o=1$.
 \end{proof}

\begin{proof} [Proof of Theorem \ref{thm13}] Since $(M, F)$ is a Berwald space and $\mathfrak m=\mathfrak m_{BH}$, we have $\mathbf S=0$. Hence ${\bf Ric}_N={\bf Ric}$ for $N\geq n$. In particular, ${\bf Ric}_n\geq0$.

Since $\lim_{r\to 0}\frac {m_{BH}(B^+_r(x))}{(\omega_nr^n)}=1$,   Proposition \ref{prop21} implies that there is a constant $c>0$ such that $m_{BH}(B^+_r(x))\leq cr^n$ for any $r>0$. If $N>n$, then, by the assumption,
 $$0<\Theta=\lim_{r\to \infty}\frac{m_{BH}(B^+_r(x))}{\omega_Nr^N}\leq c(\omega_N)^{-1}\lim_{r\to \infty}r^{n-N}=0,$$ which is impossible. Hence $N=n$.

By Theorem \ref{thm12}, there is a point $o\in M$ such that $\Lambda_o=1$, $\mathfrak i_x=+\infty$ for any $x\in M$,  $\Theta=1$  and $F$ is of zero flag curvature. Since $(M, F)$ is  Berwaldian, the parallel translation preserves the Minkowski norms (see \cite[Proposition 10.1.1]{BCS}). Consequently, all tangent spaces $(T_xM, F_x)$ are linearly isometric to $(T_oM,F_o)$. From this and $\Lambda_o=1$, we get $\Lambda_x=1$ for any $x\in M$ and hence $\Lambda\equiv 1$, i.e., $F$ is reversible.

 Finally,  since $\mathfrak i_o=+\infty$, the exponential map $\exp_o: T_oM\longrightarrow M$ is a global diffeomorphism. Let $\gamma(t)=\exp_o(ty)$ be a geodesic with $\gamma(0)=o$ and $\dot\gamma(0)=y\in T_oM$. Since $\mathbf K=0$, the Jacobi field $J$ along $\gamma$ with $J(0)=0$ and $D_{\dot\gamma}^{\dot\gamma}J(0)=v\in T_oM$ is given by $J(t)=tP_t(v)$, where $P_t$ denotes the parallel translation along $\gamma$. On the other hand, define the geodesic variation of $\gamma_y$ by $\alpha(t, s)=\exp_ot(y+sv)$ for $s\in (-\varepsilon, \varepsilon)$. Its variation vector field is exactly the Jacobi field $J(t)$, which is equal to $\frac {\partial}{\partial s}\alpha(t, s)|_{s=0}=(d\exp_o)_y(tv)$. By uniqueness of $J$ and letting $t=1$, we have $(d\exp_o)_y(v)=P_1(v)$. Since the parallel translation on a Berwald space preserves $F$, we get
$$ F_{\exp_o(y)}\bigl((d\exp_o)_y(v)\bigr)=F_o(v).$$ Thus $\exp_o$ is a global Finsler isometry from the Minkowski space $(T_oM, F_o)$ onto $(M, F)$.  \end{proof}

\section{Application: Faber--Krahn's inequality }\label{section7}

In this section, we apply Theorem \ref{thm11} to prove Theorem \ref{thm14}. We first prove the following lemma.

\begin{lem} \label{lem61} Let $(M, F, \mathfrak m)$ be an $n\,(\geq 2)$--dimensional forward complete Finsler measure space and $\Omega$ be a bounded domain in $M$. Then, for any $1<p<N$ and $N\geq n$,  the embedding $ W_0^{1,p}(\Omega)\hookrightarrow L^{p_N^*}(\Omega)$ is continuous, where $p_N^*=\frac{pN}{N-p}$.  \end{lem}
\begin{proof} Since $\Omega$ is a bounded domain, there is an $R>0$ large enough such that $\overline \Omega\subset B^+_R(x)$. Since $(M, F)$ is forward complete, $\overline \Omega$ is compact by Hopf--Rinow's Theorem and $m(\Omega)<\infty$.

{\it Case 1}. \(1<p<n\le N\).  In this case, the Sobolev embedding theorem (\cite[Theorem 10.0.4] {Xia3}) gives a continuous embedding:
\beqn W_0^{1, p}(\Omega)\hookrightarrow L^{p_n^*}(\Omega),    \qquad    p_n^*: =\frac{np}{n-p}>p. \eeqn
Let \(p_N^*=Np/(N-p)\) for \(1<p<N\). Then $p_N^*>p$ and \(p_n^*\ge p_N^*\). Since \(m(\Omega)<\infty\), H\"{o}lder's inequality implies that
$ L^{p_n^*}(\Omega)\hookrightarrow L^{p_N^*}(\Omega)$.  Consequently, \(W_0^{1,p}(\Omega)\hookrightarrow L^{p_N^*}(\Omega)\).

 {\it Case 2}. \(1<n\le p<N\).  If $p=n$, the embedding $W_0^{1, p}(\Omega)\hookrightarrow L^q(\Omega)$ for any \(1<q< \infty\) is standard. Taking \(q=p_N^*>n\) yields the required conclusion. If $p>n$, then the embedding $W_0^{1, p}(\Omega)\hookrightarrow C^\alpha(\Omega)$ is continuous by the Sobolev embedding theorem as above, where $\alpha=\frac {p-n}p\in (0, 1)$. Note that the function in \(C^\alpha(\Omega)\) belongs to $L^\infty(\Omega)$. This means that  \(C^\alpha(\Omega)\hookrightarrow L^{p_N^*}(\Omega)\). Hence we have $W_0^{1, p}(\Omega)\hookrightarrow L^{p_N^*}(\Omega)$. The proof is finished.
\end{proof}

\begin{proof}[Proof of Theorem \ref{thm14}] From the proof of Lemma \ref{lem61}, one obtains that $\overline\Omega$ is compact and $m(\Omega)<\infty$. Hence $\Lambda_\Omega=\Lambda^*_\Omega<\infty$.
Note that $W_0^{1, p}(\Omega)=\overline{C_0^\infty(\Omega)}$ with respect to the norm $\|\cdot\|_{1, p}$.  For any $u\in W_0^{1, p}(\Omega)$, choose $u_j\in C_0^\infty(\Omega)$ such that $\|u_j- u\|_{1, p}\rightarrow 0$. For each $u_j\in C_0^\infty(\Omega)$,  define its zero extension $\tilde u_j$ by
 \beqn \tilde u_j(x)=\left\{\begin{array}{ll} u_j(x), & x\in \Omega, \\
 0, & x \in M\setminus\Omega. \end{array} \right. \eeqn Then $\tilde u_j\in C_0^\infty(M)$. Moreover $d\tilde u_j=du_j$ on $\Omega$ and $d\tilde u_j=0$ on $M\setminus\Omega$.
 Applying Theorem \ref{thm11} to \(\tilde u_j\) and using $\Lambda_\Omega < \infty$ yield
\beq \label{4.28*}  \left(\int_\Omega | u_j|^{p_N^*}\,d\mathfrak m\right)^{1/p_N^*} \le \Lambda_\Omega \,\Theta^{-1/N}\operatorname{AT}(N, p)\,
\left(\int_\Omega F^*(x, d u_j)^p\, d\mathfrak m\right)^{1/p}. \eeq
Lemma \ref{lem61} shows that the integral on the left hand side converges to $\left(\int_\Omega | u|^{p_N^*}\,d\mathfrak m\right)^{1/p_N^*}$. By the triangle inequality and $\Lambda<\infty$, we get
\beqn \left|F^*(du_j)- F^*(du)\right|\leq \max\left\{F^*(du_j- du), F^*(du - du_j)\right\}\leq \Lambda_\Omega F^*(du_j-du),\eeqn which implies that the integral on the right hand side in (\ref{4.28*}) also converges. Consequently,
\beq \label{4.28}  \left(\int_\Omega | u|^{p_N^*}\,d\mathfrak m\right)^{1/p_N^*} \le \Lambda_\Omega \,\Theta^{-1/N}\operatorname{AT}(N, p)\,
\left(\int_\Omega F^*(x, d u)^p\, d\mathfrak m\right)^{1/p}. \eeq
Since $1<p<p_N^*$ and $m(\Omega)<\infty$, by H\"older's inequality, we have
\beq \label{4.29}
 \int_\Omega |u|^p\, d\mathfrak m=\int_\Omega |u|^p \cdot 1\, d\mathfrak m &\le&\left(\int_\Omega |u|^{p_N^*}\, d\mathfrak m\right)^{p/p_N^*}
\left(\int_\Omega 1\, d\mathfrak m\right)^{1-p/p_N^*} \\ \nonumber
 &=& m(\Omega)^{p/N}
\left(\int_\Omega |u|^{p_N^*}\, d\mathfrak m\right)^{p/p_N^*}.
\eeq
Combining \eqref{4.28} with \eqref{4.29} together yields
\beqn \left(\int_\Omega |u|^p\, d\mathfrak m\right)^{1/p} \le \Lambda_\Omega \cdot\operatorname{AT}(N, p)\,\Theta^{-1/N}\,m(\Omega)^{1/N} \left(\int_\Omega F^*(x,du)^p\,d\mathfrak m\right)^{1/p},\eeqn
that is,
\beqn
\frac{\displaystyle\int_\Omega F^*(x, du)^p\, d\mathfrak m} {\displaystyle\int_\Omega |u|^p\, d\mathfrak m} \ge \left(\Lambda_\Omega\cdot\operatorname{AT}(N, p)\right)^{-p}\, \left(\frac{\Theta}{m(\Omega)}\right)^{p/N}. \eeqn
Taking the infimum on both sides of this inequality for all nonzero $u\in W_0^{1,p}(\Omega)$ yields \eqref{FK}.
\end{proof}

Finally, we show that the lower bound
in \eqref{FK} is not sharp, even  when $\Lambda=1$.
Consider $n\geq3$, $p=2$ and the standard Euclidean space $(\mathbb R^n,|\cdot|,\mathcal L^n)$ with $N=n$ and $\Lambda=1$ as an example, where $\mathcal L^n$ is the standard Lebesgue measure in $\mathbb R^n$. In this case, $\Theta=1$. For a smooth bounded open set $\Omega$ in $\mathbb R^n$, by Theorem \ref{thm14}, we have
\beqn \lambda_{1, 2}(\Omega) \ge \operatorname{AT}(n,2)^{-2}\,\operatorname{Vol}(\Omega)^{-2/n}.\eeqn
On the other hand, the classical sharp Faber--Krahn inequality on $\Omega\subset \mathbb{R}^n$ asserts that
\beqn \lambda_{1,2}(\Omega) \ge j_{\frac{n}{2}-1}^{2}\,\omega_n^{2/n}\,\operatorname{Vol}(\Omega)^{-2/n}, \eeqn
where $j_{\frac n2-1}$ denotes the first positive zero of the Bessel function of the first kind $J_{\frac n2-1}$. See \cite{OLBC} for the Bessel functions and \cite{Hen} for the sharp constant. Now we claim that
\beq \label{4.30} j_{\frac{n}{2}-1}^{2}\,\omega_n^{2/n} > \operatorname{AT}(n,2)^{-2} \qquad \forall\, n\ge 3. \eeq
In fact, let $u\not\equiv0$ be the first Dirichlet eigenfunction on the unit Euclidean open ball $\Omega: =\mathbb{B}^n(1)$, so that $\lambda_{1,2}(\mathbb{B}^n(1))=j_{n/2-1}^{2}$ and $\int_{\mathbb{B}^n(1)}|\nabla u|^2=j_{n/2-1}^{2}\int_{\mathbb{B}^n(1)}u^2$. Since $\frac12-\frac{1}{2_n^*}=\frac1n$ when $n\geq 3$, the sharp Sobolev inequality \eqref{4.28} and H\"older's inequality in \eqref{4.29} give
\beqn j_{\frac{n}{2}-1}^{2}\int_{\mathbb{B}^n(1)}u^2=\int_{\mathbb{B}^n(1)}|\nabla u|^2 \ge \operatorname{AT}(n,2)^{-2}\Bigl(\int_{\mathbb{B}^n(1)}u^{2_n^*}\Bigr)^{2/2_n^*} \ge \operatorname{AT}(n, 2)^{-2}\,\omega_n^{-2/n}\int_{\mathbb{B}^n(1)}u^2 ,
\eeqn
Hence $j_{n/2-1}^{2}\omega_n^{2/n}\ge \operatorname{AT}(n,2)^{-2}$. If $j_{n/2-1}^{2}\omega_n^{2/n}= \operatorname{AT}(n,2)^{-2}$, then  the equality in H\"older's inequality holds, which implies that $|u|^{2_n^*}$ is constant a.e.\ on $\mathbb{B}^n(1)$. Thus $u$ is constant and $\nabla u\equiv0$, a.e. on $\mathbb{B}^n(1)$, contradicting $\lambda_{1,2}(\mathbb{B}^n(1))>0$. Consequently, \eqref{4.30} holds for $n\ge3$ and  the lower bound in (\ref{FK}) is not optimal in general.

\bigskip
\noindent {\bf Acknowledgement}
The authors would like to thank Professor A. Krist\'{a}ly for his sending us his papers \cite{KMM}--\cite{Kristaly} on the Sobolev inequality on Finsler measure spaces after finishing the first version of the manuscript. We cited these references and explained the differences from present manuscript in the introduction.

 \bigskip
 \noindent {\bf AI usage}. The present work was started and mostly completed before the AI era.  AI tools were used to modify several gaps in the proofs of Theorems 5.1 and 1.2, and proofread. The paper was written entirely by the authors.

\end{document}